\documentclass[11pt,a4paper]{article}
\usepackage[utf8]{inputenc}
\usepackage{amsmath}
\usepackage{amsfonts}
\usepackage[colorlinks,linkcolor=blue,anchorcolor=blue,citecolor=blue]{hyperref}
\usepackage{amssymb}
\usepackage{extarrows}
\usepackage{amsthm}
\usepackage{enumerate}
\PassOptionsToPackage{normalem}{ulem}
\usepackage{ulem}
\usepackage[margin=1.0in]{geometry} 
\usepackage{array}
\usepackage{cases}
\usepackage{mathrsfs}
\usepackage{longtable}
\allowdisplaybreaks[4]
\usepackage{color}
\usepackage{dsfont}
\usepackage{marginnote}
\usepackage{enumitem}
\usepackage{verbatim}
\usepackage{graphicx}
\usepackage{algorithm}
\usepackage[noend]{algpseudocode}
\theoremstyle{plain}
\newtheorem{theorem}{\protect Theorem}[section]
\newtheorem{prop}[theorem]{\protect Proposition}
\newtheorem{definition}[theorem]{\protect Definition}

\newtheorem{lemma}[theorem]{\protect Lemma}
\newtheorem{remark}[theorem]{\protect Remark}
\newtheorem{assumption}{\protect Assumption}

\title{A Model-Free Reinforcement Learning Algorithm for Exploratory Time-Inconsistent Stochastic Control Problems}
\author{Keyu Zhang\thanks{Department of Applied Mathematics, The Hong Kong
Polytechnic University, Kowloon, Hong Kong. \url{keyu1.zhang@polyu.edu.hk}}}
\date{\vspace{-0.3cm}}

\begin{document}
\maketitle

\begin{abstract}
In this paper, we develop a model-free continuous-time reinforcement learning framework for general entropy-regularized time-inconsistent stochastic control problems with unknown drift and running reward. Utilizing the exploratory equilibrium Hamilton--Jacobi--Bellman (EEHJB) equation and probabilistic representations, we recast computing the equilibrium policy into a model-free fixed-point formulation using state transition samples and reward observations. We then construct a discrete-time scheme of the fixed-point formulation via Euler discretization and carry out a quantitative error analysis of the associated discrete operators, establishing theoretical convergence guarantees for approximating the equilibrium policy over an arbitrary finite horizon. Building upon these results, we devise a model-free learning algorithm and demonstrate its satisfactory performance in a finite-horizon retirement withdrawal problem under weighted discounting.

\vspace{0.12in}
\end{abstract}

\section{Introduction}

Classical stochastic optimal control rests on Bellman's principle of optimality, under which an optimal policy chosen at an initial time remains optimal when re-evaluated along the subsequent state trajectory. In many decision problems across finance and economics, however, preferences shift across time or states so that a decision maker has an incentive to revise an earlier plan. This phenomenon of time inconsistency arises, for instance, under non-exponential discounting, when running or terminal payoffs depend on the initial time and state, or when the objective involves a nonlinear function of conditional expectations. A widely accepted approach to handling time inconsistency, pioneered by Strotz~\cite{strotz1955myopia}, formulates the problem as an intra-personal game among the continuum of an agent's current and future selves and seeks a \textit{subgame perfect Nash equilibrium}. In continuous-time diffusion models, this game-theoretic approach was developed systematically in \cite{EP08,EMP12,yong2012time,BMZ14,bjork2017time} (see also the monograph~\cite{BjorkKhapkoMurgoci2021}), characterizing equilibrium policies via coupled systems of non-local partial differential equations (PDEs), known as \textit{extended} or \textit{equilibrium Hamilton--Jacobi--Bellman (HJB)} equations. Subsequent studies have further advanced the well-posedness theory and applications of these non-local PDE systems; see, e.g., \cite{he2021equilibrium,lei_nonlocal_2023,lei_nonlocality_2024,liang2026time} and the references therein.

Solving extended or equilibrium HJB equations, much like classical HJB equations, requires full specification of the state dynamics and reward functions. In practice, however, an agent may observe state transitions and realized rewards after taking actions without knowing the analytical forms of the dynamics or payoff functions. In particular, dynamic coefficients such as the drift of a diffusion process are statistically difficult to estimate accurately from finite sample paths. Because optimal and equilibrium policies can be highly sensitive to parameter misspecification, separating statistical estimation from control computation frequently leads to misleading decisions. This challenge has motivated extensive recent work on continuous-time reinforcement learning (RL), which learns policies directly through trial-and-error interactions with an unknown environment. For continuous-time stochastic control, Wang et al.~\cite{wang2020reinforcement} introduced an entropy-regularized exploratory framework in which measure-valued (relaxed) policies model randomized exploration and Shannon entropy governs the trade-off between exploration and exploitation. Building on this framework, Jia and Zhou developed model-free methods for policy evaluation~\cite{jia2022evaluation}, policy gradient and actor-critic learning~\cite{jia2022gradient}, and $q$-learning~\cite{jia2023q} using martingale characterizations. This exploratory paradigm has since been extended to a wide range of settings; see, e.g., \cite{guo2022entropy,wei2025continuous,pham25,dong2024randomized,HLYZ25,bo2025optimal}. Despite this rapid algorithmic progress, rigorous convergence analysis for continuous-time learning schemes has only recently begun to emerge. For model-based policy iteration algorithms (PIAs) under entropy regularization, convergence was established via PDE and probabilistic methods in \cite{huang2025convergence,tran2025policy,ma2026probabilistic}. Recently, Ma et al.~\cite{ma2026learning} developed a model-free fixed-point learning framework with explicit convergence guarantees for time-consistent exploratory control problems.

In contrast, RL for time-inconsistent control remains far less explored, as the failure of dynamic programming invalidates standard Bellman updates and policy improvement results. In discrete-time Markov decision processes, Lesmana and Pun~\cite{lesmana2025subgame} developed a backward policy iteration method for learning subgame perfect equilibria. In continuous-time mean--variance portfolio management, Dai et al.~\cite{dai2023equilibrium} investigated regularized equilibrium policies and proposed an actor-critic algorithm; however, their convergence proof for policy iteration relies on the linear--quadratic (LQ) structure and requires an initial policy sufficiently close to an equilibrium. In a general non-LQ diffusion setting, Huang et al.~\cite{huang2026policy} recently derived the \textit{exploratory equilibrium Hamilton--Jacobi--Bellman (EEHJB) equation}, characterized regularized equilibrium policies in Gibbs form, and proved both its classical well-posedness and the global exponential convergence of a PIA. However, the PIA in \cite{huang2026policy} is \textit{model-based}: updating the Gibbs policy at each step requires explicit knowledge of the drift and running reward functions. In a continuous-time model-free setting, Guo et al.~\cite{guo2026deterministic} proposed a two-stage method for learning deterministic equilibrium policies under general sources of time inconsistency, combining deterministic policy gradients for an auxiliary control problem with inner fixed-point iterations for the auxiliary value functions. While \cite{guo2026deterministic} proves convergence of the fixed-point iteration for the auxiliary functions, convergence of the full policy-gradient algorithm to an equilibrium policy remains open. Designing a continuous-time model-free RL method with rigorous convergence guarantees for the equilibrium policy in general (non-LQ) time-inconsistent stochastic control problems therefore calls for new efforts.

In this paper, we bridge this gap for a general finite-horizon entropy-regularized time-inconsistent stochastic control model with unknown drift $b$ and running reward $r$. Following the general formulation in \cite{huang2026policy}, the controlled diffusion has a known, control-independent diffusion coefficient $\sigma$, while the objective accommodates a general discount function $\delta$, initial-state dependence in $r$, initial time--state dependence in the terminal payoffs, and a nonlinear function of the terminal expectation (with $\sigma$, $\delta$, and the terminal payoff functions assumed known; see Remark~\ref{rem:mf_setting}(ii)). In the EEHJB characterization, the equilibrium policy $\pi^*$ takes a Gibbs form determined by the spatial gradients $(V_x^{*,1},V_x^{*,2})$ and the second auxiliary function $V^{*,2}$. A key structural observation is that the unknown coefficients $b$ and $r$ enter the EEHJB equation and $\pi^*$ only through the action-dependent functions $(Q^{1,*},Q^{2,*})$ defined in \eqref{eq:mf_exactQ}. Motivated by Ma et al.~\cite{ma2026learning}, rather than estimating $b$ and $r$ separately, we reformulate equilibrium computation as a closed model-free fixed-point system for the equilibrium tuple $\Theta^*=(V_x^{*,1},V_x^{*,2},V^{*,2},Q^{1,*},Q^{2,*})$ via stochastic representations and one-step state transitions (see Section~\ref{subsec:mf_plan}). %

Building on this fixed-point formulation, we construct a discrete-time model-free scheme via Euler discretization of the stochastic representations and formulate the learning problem as minimizing a loss function over bounded candidate tuples. Through a quantitative error analysis of the discrete fixed-point operators, we establish explicit convergence guarantees in two stages. First, using regularity estimates of $\Theta^*$ (Lemma~\ref{lem:mf_regular}), we obtain a consistency estimate of order $\mathcal{O}(\sqrt{\Delta t})$ for the discrete scheme at step size $\Delta t$ (Proposition~\ref{prop:mf_consistency}) together with Lipschitz stability estimates for the discrete operators and the induced Gibbs policy (Lemma~\ref{lem:mf_stability}). When the time horizon is sufficiently short, these estimates imply that approximate minimizers of the loss function recover both $\Theta^*$ and the equilibrium policy $\pi^*$ uniformly on the time grid, up to the discretization and optimization errors (Theorem~\ref{thm:mf_local}). Second, for an arbitrary finite horizon $T>0$, combining a partition of $[0,T]$ into short subintervals with backward induction extends this local guarantee to a global uniform error bound (Theorem~\ref{thm:mf_global}). Guided by these theoretical guarantees, we further design an implementable model-free learning algorithm (Algorithm~\ref{alg:mf_general}) that parameterizes the candidate tuple with neural networks and minimizes a smooth empirical loss, and validate its accuracy against a finite-difference benchmark on a finite-horizon retirement withdrawal problem under weighted discounting.

Although our probabilistic fixed-point approach is motivated by Ma et al.~\cite{ma2026learning}, extending it to the time-inconsistent setting is far from straightforward and requires several new analytical ingredients. First, establishing the consistency estimate (Proposition~\ref{prop:mf_consistency}) requires joint regularity of $\Theta^*$ with respect to both the reference variables $(\tau,y)$ and the flow variables $(t,x)$, which is not fully provided by \cite{huang2026policy}; we therefore carry out a delicate analysis in Lemma~\ref{lem:mf_regular} to obtain the required Lipschitz and $1/2$-H\"older bounds in $(\tau,t,y,x)$. This regularity suffices to establish the $\mathcal{O}(\sqrt{\Delta t})$ consistency estimate (Lemma~\ref{lem:mf_contrast} and Proposition~\ref{prop:mf_consistency}), avoiding the third-order spatial derivative assumption on the value function in \cite[Assumption~3.1]{ma2026learning}; in particular, all regularity needed for our analysis follows directly from verifiable assumptions on the model data (Assumption~\ref{assump:regularity}). Second, in contrast to \cite{ma2026learning}, time inconsistency couples $Q^{1,*}$, $V^{*,2}$, and $Q^{2,*}$ inside the Gibbs density, requiring a careful stability analysis across all five components of $\Theta^*$ (Lemma~\ref{lem:mf_stability} and Theorem~\ref{thm:mf_local}). Finally, to the best of our knowledge, this is the first paper to develop a model-free learning framework with global convergence guarantees for general exploratory time-inconsistent stochastic control problems.

The rest of the paper is organized as follows. In Section~\ref{sec:formulation}, we formulate the control problem and recall its equilibrium characterization. In Section~\ref{subsec:mf_plan}, we derive the model-free fixed-point formulation. Based on this formulation, we construct and analyze a discrete-time scheme for a small time horizon in Section~\ref{subsec:mf_small}, and extend the analysis to a general finite horizon in Section~\ref{subsec:mf_general}. Section~\ref{subsec:mf_numerical} presents the implementable learning algorithm together with a numerical example. Proofs of the auxiliary lemmas are collected in the Appendix.

\subsection{Notations}\label{subsect:notation}
 We denote by $x \cdot y$ the Euclidean inner product (and use the same notation for matrix--vector and matrix--matrix products), and by $|\cdot|$ the Euclidean norm on vectors and the Frobenius norm on matrices. For $0 \leq s_1 \leq s_2 < \infty$, define $\Delta[s_1,s_2]:=\{(\tau,t):s_1\leq t\leq s_2,\ 0\leq\tau\leq t\}$. We use both $\partial_{\cdot}\phi$ and $\phi_{\cdot}$ to denote derivatives, whichever is more convenient.

For $\varphi: [s_1, s_2] \times \mathbb{R}^d \to \mathbb{R}$, define $\|\varphi\|^{(0)} := \sup_{(t,x) \in [s_1, s_2] \times \mathbb{R}^d} |\varphi(t,x)|$ and
\[
 \|\varphi\|^{(2)} := \|\varphi\|^{(0)} + \|\varphi_t\|^{(0)} + \sum_{i=1}^d \|\varphi_{x_i}\|^{(0)} + \sum_{i,j=1}^d \|\varphi_{x_i x_j}\|^{(0)}.
\]
We also use $\|\cdot\|^{(0)}$ for the supremum norm of functions on $[0, T]$ or $\mathbb{R}^d$, adding a subscript $K$ (e.g., $\|\varphi\|_K^{(0)}$) when emphasizing a domain $K \subseteq [0, T] \times \mathbb{R}^d$. For a vector- or matrix-valued function, its norm is the sum of the norms of its entries. Denote by $C^2([s_1, s_2] \times \mathbb{R}^d)$ the space of real-, vector-, or matrix-valued functions $\varphi$ such that $\varphi,\varphi_t,\varphi_x,\varphi_{xx}$ exist, are jointly continuous on $[s_1, s_2] \times \mathbb{R}^d$, and satisfy $\|\varphi\|^{(2)} < \infty$; $C^2([0, T])$ denotes the space of twice continuously differentiable functions on $[0, T]$. For $\alpha \in (0, 1)$, we adopt the standard parabolic H\"older norm $\|\cdot\|^{(2+\alpha)}$ in line with \cite{ladyzenskaja_linear_nodate} and the corresponding Banach spaces $C^{2+\alpha}([s_1, s_2] \times \mathbb{R}^d)$ and $C^{2+\alpha}(\mathbb{R}^d)$ (see \cite[Section~1.1]{huang2026policy}).

For functions $\psi(\tau, t, y, x)$ on $\Delta[0, T] \times \mathbb{R}^d \times \mathbb{R}^d$, define for $\gamma \in \{0, 2\}$ and $\alpha \in (0, 1)$ the norms
\begin{align*}
 [\psi]^{(\gamma)}_{[0, T]} &:= \sup_{\tau \in [0, T],\, y \in \mathbb{R}^d} \|\psi(\tau, \cdot, y, \cdot)\|^{(\gamma)}_{[\tau, T] \times \mathbb{R}^d},\\
 \|\psi\|_{[0, T]}^{(2+\alpha)} &:= \sup_{\tau \in [0, T],\, y \in \mathbb{R}^d} \Big\{ \|\psi(\tau, \cdot, y, \cdot)\|_{[\tau, T] \times \mathbb{R}^d}^{(2+\alpha)} + \|\psi_{\tau}(\tau, \cdot, y, \cdot)\|_{[\tau, T] \times \mathbb{R}^d}^{(2+\alpha)}\\
 &\qquad\qquad\qquad + \|\psi_y(\tau, \cdot, y, \cdot)\|_{[\tau, T] \times \mathbb{R}^d}^{(2+\alpha)} \Big\}.
\end{align*}
Following \cite[Section~1.1]{huang2026policy}, these norms induce the Banach spaces
\begin{align*}
 \Theta_{[0, T]}^{(2)} &:= \big\{ \psi : [\psi]_{[0, T]}^{(2)} < \infty,\ \psi, \psi_t, \psi_x, \psi_{xx} \in C(\Delta[0, T] \times \mathbb{R}^d \times \mathbb{R}^d) \big\},\\
 \Xi_{[0, T]}^{(2+\alpha)} &:= \big\{ \psi \in C(\Delta[0, T] \times \mathbb{R}^d \times \mathbb{R}^d) : \|\psi\|_{[0, T]}^{(2+\alpha)} < \infty \big\}.
\end{align*}

\section{Problem Formulation}\label{sec:formulation}
In this section, we recall the entropy-regularized time-inconsistent stochastic control problem in \cite{huang2026policy}, together with the standing assumptions and the associated exploratory equilibrium Hamilton--Jacobi--Bellman (EEHJB) equation.

\subsection{Entropy-regularized time-inconsistent stochastic control}
Fix $d,\ell,m\in\mathbb N$ and a finite time horizon $T>0$. Let $(\Omega, \mathcal{F}, \mathbb{P})$ be a complete probability space carrying a standard $d$-dimensional Brownian motion $W = \{W_s\}_{0 \leq s \leq T}$, and let $\mathbb{F} = \{\mathcal{F}_s\}_{0 \leq s \leq T}$ denote the $\mathbb{P}$-augmented natural filtration generated by $W$. Consider an action space $\mathbb{A} \subseteq \mathbb R^\ell$ with a positive finite volume, i.e., $0 < |\mathbb{A}| < \infty$, and let $\mathscr{P}_0(\mathbb{A})$ be the set of all probability density functions $\rho$ on $\mathbb{A}$. The Shannon entropy of $\rho\in\mathscr{P}_0(\mathbb{A})$ is defined by $\mathcal{H}(\rho) := -\int_{\mathbb{A}} \rho(a) \ln \rho(a)\,da$. For any Borel subset $\mathcal{D}$ of a Euclidean space, any measurable $\phi: \mathcal{D} \times \mathbb{A} \to \mathbb R$ (or $\mathbb R^d$), and any $\rho\in\mathscr{P}_0(\mathbb{A})$, we define
\begin{equation*}
	\tilde{\phi}(\xi, \rho) := \int_{\mathbb{A}} \phi(\xi, a) \rho(a)\,da, \qquad \xi \in \mathcal{D}.
\end{equation*}

Let $\Pi$ be the set of exploratory (relaxed) policies $\pi: [0, T] \times \mathbb{R}^d \to \mathscr{P}_0(\mathbb{A})$. For any $(t, x) \in [0, T] \times \mathbb{R}^d$ and $\pi \in \Pi$, the exploratory state dynamics $\{X_s^\pi\}_{s \in [t, T]}$ is governed by the SDE
\begin{equation}\label{sde_1}
 dX_s^\pi = \tilde{b}(s, X_s^\pi, \pi(s, X_s^\pi))\,ds + \sigma(s, X_s^\pi)\,dW_s, \qquad X_t^\pi = x \in \mathbb{R}^d,
\end{equation}
where $b: [0, T] \times \mathbb{R}^d \times \mathbb{A} \to \mathbb{R}^d$ and $\sigma: [0, T] \times \mathbb{R}^d \to \mathbb{R}^{d \times d}$ are measurable functions. The objective functional is given by
\begin{align}
 J^{\pi}(t,x) &:= \mathbb{E}_{t,x} \bigg[ \int_{t}^{T} \delta(s-t) \Big( \tilde{r}(x, s, X^\pi_s, \pi(s, X_s^\pi)) + \lambda \mathcal{H}(\pi(s, X_s^\pi)) \Big)\,ds + F(t, x, X^\pi_T) \bigg] \notag\\
 &\quad + G(t, x, \mathbb{E}_{t,x}[h(X^\pi_T)]),\label{J^pi}
\end{align}
where $\delta: [0, T] \to \mathbb{R}^+$ is a general discount function (non-increasing with $\delta(0)=1$), $\lambda > 0$ is the temperature parameter, and $r:\mathbb{R}^d \times [0, T] \times \mathbb{R}^d \times \mathbb{A} \to \mathbb{R}$, $F:[0, T] \times \mathbb{R}^d \times \mathbb{R}^d\to \mathbb R$, $G:[0, T] \times \mathbb{R}^d \times \mathbb{R}^m\to\mathbb R$, and $h:\mathbb{R}^d \to \mathbb{R}^m$ are given measurable functions.

\begin{definition}[Admissible Policy]\label{def:adm}
A policy $\pi \in \Pi$ is \textit{admissible} if:
\begin{enumerate}
    \item[(i)] $(t,x,a)\mapsto\pi(t,x)(a)$ is Borel measurable, and for each $a\in\mathbb A$ and $(t,x)\in[0,T]\times\mathbb R^d$,
\[\lim_{(s,z)\to(t,x),\,s\in[t,T]}\pi(s,z)(a)=\pi(t,x)(a).\]
    \item[(ii)] For every $(t,x)\in[0,T)\times\mathbb R^d$, SDE~\eqref{sde_1} admits a unique strong solution $\{X_s^\pi\}_{s\in[t,T]}$.
    \item[(iii)] For every $(t,x)\in[0,T]\times\mathbb R^d$,
    \begin{align*}
        \mathbb E_{t,x}\bigg[
        &\int_t^T \delta(s-t)\int_{\mathbb A}
        \big(|r(x,s,X_s^\pi,a)|+\lambda|\ln\pi(s,X_s^\pi)(a)|\big)\pi(s,X_s^\pi)(a)\,da\,ds\\
        &\quad +|F(t,x,X_T^\pi)|+|h(X_T^\pi)|
        \bigg]<\infty.
    \end{align*}
    \item[(iv)] For every $t\in[0,T)$, there exists $\tilde t\in(t,T]$ such that, for every $x\in\mathbb R^d$,
    \begin{equation*}
        \mathbb E_{t,x}\bigg[\int_{\mathbb A}\sup_{s\in[t,\tilde t]}
        \Big\{\pi(s,X_s^\pi)(a)\big(1+|\ln\pi(s,X_s^\pi)(a)|\big)\Big\}\,da\bigg]<\infty.
    \end{equation*}
\end{enumerate}
The set of all admissible policies is denoted by $\mathcal{A}$.
\end{definition}

The objective functional accommodates several sources of time-inconsistency: non-exponential discounting $\delta$, initial state dependence in $(r, F, G)$, and the nonlinear expectation term $G(t, x,\allowbreak \mathbb{E}_{t,x}[h(X_T^\pi)])$; we therefore consider equilibrium policies under time-consistent planning in the intra-personal game. 
\begin{definition}[Equilibrium Policy]\label{def:equilibrium}
We say $\pi^*\in\mathcal A$ is a (regularized) equilibrium policy
for \eqref{J^pi} if, for any $(t,x)\in[0,T)\times\mathbb R^d$
and any $\pi_0\in\mathcal A$ such that the perturbed policy
$\pi^*_{t,\epsilon,\pi_0}$ defined by
\begin{equation*}
    \pi^*_{t,\epsilon,\pi_0}(s,z):=
    \begin{cases}
        \pi_0(s,z),&s\in[0,t+\epsilon),\\
        \pi^*(s,z),&s\in[t+\epsilon,T],
    \end{cases}
    \qquad z\in\mathbb R^d,
\end{equation*}
remains in $\mathcal A$ for all sufficiently small
$\epsilon\in(0,T-t)$, we have
\begin{equation*}
    \limsup_{\epsilon\downarrow0}
    \frac{
        J^{\pi^*_{t,\epsilon,\pi_0}}(t,x)-J^{\pi^*}(t,x)
    }{\epsilon}\leq0.
\end{equation*}
\end{definition}

\subsection{Standing assumptions and the EEHJB equation}
We now present the standing regularity assumptions and the EEHJB equation characterizing equilibrium policies.
\begin{assumption} \label{assump:regularity}
The following regularity conditions hold:
	\begin{enumerate}
		\item[(i)] For any fixed $a \in \mathbb{A}$ and $y \in \mathbb{R}^d$, the function $\phi \in \{b(\cdot, \cdot, a), r(y, \cdot, \cdot, a), r_y(y, \cdot, \cdot, a), \sigma(\cdot, \cdot)\}$ belongs to $C^{2}([0, T] \times \mathbb{R}^d)$ and there exists $C_0>0$, independent of $(a,y)$, such that $\|\phi\|^{(2)} \leq C_0$. For each fixed $a \in \mathbb{A}$, $r(\cdot, \cdot, \cdot, a)$, $r_t(\cdot, \cdot, \cdot, a)$, $r_x(\cdot, \cdot, \cdot, a)$, and $r_y(\cdot, \cdot, \cdot, a)$ are jointly continuous in $(y, t, x)$.
		\item[(ii)]  $\sigma$ is uniformly non-degenerate, i.e., $\sigma \sigma^\top(t, x) \geq \frac{1}{C_0} I_d$ for all $(t, x) \in [0, T] \times \mathbb{R}^d$. 
	\item[(iii)] The derivative  $\phi \in \{G_t, G_z, G_{zz}, G_{zt}, G_{zx}, G_{zxz}, G_{zzz}\}$ of $G(t, x, z)$  is continuous and locally bounded in $z$ uniformly in $(t, x)$; specifically, $|\phi(t, x, z)| \leq C(z)$ for all $(t, x, z) \in [0, T] \times \mathbb{R}^d \times \mathbb{R}^m$, where $C(\cdot)$ is a locally bounded function (i.e., bounded on any compact subset of $\mathbb{R}^m$).
		\item[(iv)] There exists $\alpha \in (0, 1)$ such that $F \in \Xi_{[0, T]}^{(2+\alpha)}$\footnote{Here $F(\tau, y, x)$ is independent of the flow time $t$, with $(\tau, y)$ acting as the reference variables.} and $h \in C^{2+\alpha}(\mathbb{R}^d)$.
      \item[(v)] The discount function $\delta$ belongs to $C^2([0, T])$. 
	\end{enumerate}
\end{assumption}

Throughout the paper, Assumption~\ref{assump:regularity} serves as our standing assumption on the regularity of the problem coefficients, and the temperature parameter $\lambda>0$ is fixed. To state the EEHJB equation, we consider the auxiliary functions $V^{\pi}(\tau, t, y, x):= V^{\pi,1}(\tau, t, y, x) + G(\tau, y, V^{\pi,2}(t, x))$ on $\Delta[0, T] \times \mathbb{R}^d \times \mathbb{R}^d$, where
\begin{align*}
 V^{\pi,1}(\tau, t, y, x) &:= \mathbb{E}_{t,x} \bigg[ \int_t^T \delta(s-\tau) \Big( \tilde{r}(y, s, X_s^\pi, \pi(s, X_s^\pi)) + \lambda \mathcal{H}(\pi(s, X_s^\pi)) \Big)\,ds + F(\tau, y, X_T^\pi) \bigg],\\
 V^{\pi,2}(t, x) &:= \mathbb{E}_{t,x} [h(X_T^\pi)].
\end{align*}
By construction, the objective functional \eqref{J^pi} is recovered on the diagonal: $J^\pi(t, x) = V^\pi(t, t, x, x)$.
Recall from \cite[Section~2.1]{huang2026policy} that an equilibrium policy can be characterized in the Gibbs form
\begin{equation}\label{eq:gibbs_policy}
 \pi^*(t, x)(a) = \Gamma(t, x, Z^*(t,x), a)
 := \frac{\exp\!\big( \frac{1}{\lambda} [b(t, x, a) \cdot Z^*(t,x) + r(x, t, x, a)] \big)}{\int_{\mathbb{A}} \exp\!\big( \frac{1}{\lambda} [b(t, x, a') \cdot Z^*(t,x) + r(x, t, x, a')] \big)\,da'},
\end{equation}
where 
\begin{equation}\label{Z}
 Z^*(t,x) := V_x^{\pi^*,1}(t, t, x, x) + \sum_{j=1}^m G_{z_j}(t, x, V^{\pi^*,2}(t, x)) V_{j,x}^{\pi^*,2}(t, x),
\end{equation}
and $V_x^{\pi^*,1}(t,t,x,x) := \partial_x V^{\pi^*,1}(\tau,t,y,x)\big|_{(\tau,y)=(t,x)}$ denotes the gradient with respect to the fourth argument evaluated on the diagonal. Under the equilibrium policy $\pi^*$, the pair $(V^{\pi^*,1},V^{\pi^*,2})$ satisfies the EEHJB equation
\begin{equation}\label{eq:EEHJB}
 \begin{cases}
  \begin{aligned}
   &V_t^{\pi^*,1}(\tau,t,y,x)+\tfrac12\operatorname{tr}\big(\sigma\sigma^\top(t,x)V_{xx}^{\pi^*,1}(\tau,t,y,x)\big)\\
   &\quad +\tilde b(t,x,\pi^*(t,x))\cdot\big[V_x^{\pi^*,1}(\tau,t,y,x)-\delta(t-\tau)Z^*(t,x)\big]\\
   &\quad +\delta(t-\tau)\Big[H(t,x,Z^*(t,x))+\tilde r(y,t,x,\pi^*(t,x))-\tilde r(x,t,x,\pi^*(t,x))\Big]=0,
  \end{aligned}\\[1ex]
  V_t^{\pi^*,2}(t, x) + \tfrac12\operatorname{tr}\big(\sigma \sigma^\top(t, x) V_{xx}^{\pi^*,2}(t, x)\big) + \tilde{b}(t, x, \pi^*(t, x)) \cdot V_x^{\pi^*,2}(t, x) = 0,\\[0.5ex]
  V^{\pi^*,1}(\tau, T, y, x) = F(\tau, y, x), \qquad V^{\pi^*,2}(T, x) = h(x),
 \end{cases}
\end{equation}
where 
\begin{equation}\label{hfunction}
 H(t, x, z) := \lambda \ln \bigg( \int_{\mathbb{A}} \exp\!\Big( \frac{1}{\lambda} \big[ b(t, x, a) \cdot z + r(x, t, x, a) \big] \Big)\,da \bigg).
\end{equation}
To compute an equilibrium, Huang et al.~\cite{huang2026policy} propose a policy iteration algorithm (PIA) and prove its exponential convergence to an equilibrium policy (see \cite[Theorem~4.1]{huang2026policy}). However, the PIA is model-based: in particular, the Gibbs mapping $\Gamma$ in \eqref{eq:gibbs_policy} depends on the full knowledge of coefficients $b$ and $r$, so the algorithm is not implementable when they are unknown. The goal of this work is to design a model-free learning algorithm with theoretical guarantees for computing an equilibrium policy without knowing $b$ and $r$.

\section{Model-Free Fixed-Point Formulation}\label{subsec:mf_plan}
In this section, inspired by \cite{ma2026learning} for optimal control problems, we aim to develop a model-free fixed-point formulation of the EEHJB equation \eqref{eq:EEHJB} for time-inconsistent control using state transition samples and reward observations from the environment, while assuming that $\sigma,F,G,h$, and $\delta$ are known (see Remark~\ref{rem:mf_setting}(ii) for more discussion).

Let $(V^{*,1},V^{*,2})\in\Theta_{[0,T]}^{(2)}\times C^2([0,T]\times\mathbb R^d)$ and $\pi^*$ denote the unique classical solution to \eqref{eq:EEHJB} and its induced Gibbs equilibrium policy established in \cite[Theorem~4.1]{huang2026policy}, respectively. Observe from \eqref{eq:gibbs_policy}--\eqref{Z} that $\pi^*$ depends on $(b, r, V^{*,1}, V^{*,2})$ only through $V^{*,2}$ and the combinations $b(t,x,a)\cdot V_x^{*,1}(t,t,x,x)+r(x,t,x,a)$ and $b(t,x,a)\cdot V_{j,x}^{*,2}(t,x)$ ($1\le j\le m$). Motivated by \cite{ma2026learning}, rather than estimating $b$ and $r$, we learn $(V_x^{*,1},V_x^{*,2},V^{*,2})$ together with $(Q^{1,*},Q^{2,*})$, defined by
\begin{equation}\label{eq:mf_exactQ}
\begin{aligned}
 Q^{1,*}(\tau,t,y,x,a) &:= b(t,x,a)\cdot V_x^{*,1}(\tau,t,y,x)+\delta(t-\tau)r(y,t,x,a),\\
 Q_j^{2,*}(t,x,a) &:= b(t,x,a)\cdot V_{j,x}^{*,2}(t,x),
\end{aligned}
\end{equation}
for $1\le j\le m$. However, unlike the time-consistent setting in \cite{ma2026learning}, the non-local structure of \eqref{eq:EEHJB} requires retaining the reference variables $(\tau,y)$ in $V_x^{*,1}(\tau,t,y,x)$ and $Q^{1,*}(\tau,t,y,x,a)$, while the nonlinear expectation term in \eqref{J^pi} necessitates learning $V^{*,2}(t,x)=\mathbb E_{t,x}[h(X_T^{\pi^*})]$.

For candidate functions $\Theta=(P^1,P^2,U^2,Q^1,Q^2)$, with $P^2=(P_j^2)_{j=1}^m$ and $Q^2=(Q_j^2)_{j=1}^m$, define
\begin{equation}\label{eq:mf_policy}
\begin{aligned}
 q_\Theta(t,x,a)&:=Q^1(t,t,x,x,a)+\sum_{j=1}^m G_{z_j}(t,x,U^2(t,x))Q_j^2(t,x,a),\\
 \pi_\Theta(t,x)(a)&:=\frac{\exp(q_\Theta(t,x,a)/\lambda)}{\int_{\mathbb A}\exp(q_\Theta(t,x,a')/\lambda)\,da'}.
\end{aligned}
\end{equation}
Setting $\Theta^*:=(V_x^{*,1},V_x^{*,2},V^{*,2},Q^{1,*},Q^{2,*})$, we have $\pi_{\Theta^*}=\pi^*$. Define also
\begin{equation}\label{eq:mf_S}
\begin{aligned}
 S^1_\Theta(\tau,t,y,x)&:=\int_{\mathbb A}Q^1(\tau,t,y,x,a)\pi_\Theta(t,x)(a)\,da+\delta(t-\tau)\lambda\mathcal H(\pi_\Theta(t,x)),\\
 S^2_{\Theta,j}(t,x)&:=\int_{\mathbb A}Q_j^2(t,x,a)\pi_\Theta(t,x)(a)\,da.
\end{aligned}
\end{equation}
By \eqref{eq:gibbs_policy}, \eqref{hfunction}, \eqref{eq:mf_exactQ}, and \eqref{eq:mf_S}, the EEHJB equation \eqref{eq:EEHJB} under $(V^{*,1},V^{*,2},\pi^*)$ reduces to
\begin{equation}\label{eq:mf_pde}
\begin{aligned}
 V_t^{*,1}(\tau,t,y,x)+\tfrac12\operatorname{tr}\big(\sigma\sigma^\top(t,x) V_{xx}^{*,1}(\tau,t,y,x)\big)+S^1_{\Theta^*}(\tau,t,y,x)&=0,\\
 V_{j,t}^{*,2}(t,x)+\tfrac12\operatorname{tr}\big(\sigma\sigma^\top(t,x) V_{j,xx}^{*,2}(t,x)\big)+S^2_{\Theta^*,j}(t,x)&=0,\qquad 1\le j\le m.
\end{aligned}
\end{equation}

To represent $(V_x^{*,1},V_x^{*,2},V^{*,2})$ from \eqref{eq:mf_pde} without involving $b$ or $r$, we recall from \cite[Section~3.2]{huang2026policy} the stochastic representations based on a reference diffusion driven solely by $\sigma$. For $(t,x)\in[0,T)\times\mathbb R^d$ and $s\in[t,T]$, define
\begin{align*}
 \mathcal X_s^{t,x}&=x+\int_t^s\sigma(u,\mathcal X_u^{t,x})\,dW_u,\\
 \nabla\mathcal X_s^{t,x}&=I_d+\sum_{v=1}^d\int_t^s \sigma_x^v(u,\mathcal X_u^{t,x})\nabla\mathcal X_u^{t,x}\,dW_u^v,
\end{align*}
where $\sigma^v$ denotes the $v$-th column of $\sigma$. For $s\in(t,T]$, set
\[
 N_s^{t,x}=\frac1{s-t}\int_t^s\big(\sigma^{-1}(u,\mathcal X_u^{t,x})\nabla\mathcal X_u^{t,x}\big)^\top dW_u.
\]
Under Assumption~\ref{assump:regularity}(i)--(ii), standard estimates yield, for $0\le t<s\le T$ and $x\in\mathbb R^d$,
\begin{equation}\label{estimate_1}
 \mathbb E|\nabla\mathcal X_s^{t,x}|^2\le Ce^{C(s-t)},\qquad
 \mathbb E|N_s^{t,x}|^2\le\frac{Ce^{C(s-t)}}{s-t},
\end{equation}
where $C$ depends only on $d$ and the coefficient bounds in Assumption~\ref{assump:regularity}. 
For any $t_1\in(t,T]$ and $0\le\tau\le t$, applying the Feynman--Kac and Bismut--Elworthy--Li formulas (see \cite{elworthy1994formulae,ma2002representation} and \cite[Section~3.2]{huang2026policy}) to \eqref{eq:mf_pde} on $[t,t_1]$ with $(\tau,y)$ fixed yields
\begin{equation}\label{eq:mf_cont_rep}
\begin{aligned}
 V_x^{*,1}(\tau,t,y,x)
 &=\mathbb E\bigg[(\nabla\mathcal X_{t_1}^{t,x})^\top V_x^{*,1}(\tau,t_1,y,\mathcal X_{t_1}^{t,x})
       +\int_t^{t_1}N_s^{t,x} S^1_{\Theta^*}(\tau,s,y,\mathcal X_s^{t,x})\,ds\bigg],\\
 V_{j,x}^{*,2}(t,x)
 &=\mathbb E\bigg[(\nabla\mathcal X_{t_1}^{t,x})^\top V_{j,x}^{*,2}(t_1,\mathcal X_{t_1}^{t,x})
       +\int_t^{t_1}N_s^{t,x} S^2_{\Theta^*,j}(s,\mathcal X_s^{t,x})\,ds\bigg],\\
 V_j^{*,2}(t,x)
 &=\mathbb E\bigg[V_j^{*,2}(t_1,\mathcal X_{t_1}^{t,x})
       +\int_t^{t_1}S^2_{\Theta^*,j}(s,\mathcal X_s^{t,x})\,ds\bigg],
\end{aligned}
\end{equation}
for $1\le j\le m$. When $t_1=T$, the terminal terms in \eqref{eq:mf_cont_rep} reduce to $(F_x, h_x, h)$; together with \eqref{eq:mf_policy}--\eqref{eq:mf_S}, \eqref{eq:mf_cont_rep} thus expresses $(V_x^{*,1},V_x^{*,2},V^{*,2})$ in terms of $(Q^{1,*},Q^{2,*})$, the associated policy $\pi_{\Theta^*}$, and the  processes $(\mathcal X^{t,x},\nabla\mathcal X^{t,x},N^{t,x})$, without requiring $b$ or $r$.

Conversely, following \cite{ma2026learning}, to approximate $(Q^{1,*},Q^{2,*})$ in \eqref{eq:mf_exactQ} from $(V_x^{*,1},V_x^{*,2})$ without knowing $b$, we rely on a simple integral identity: for any smooth function $f:\mathbb R^d\to\mathbb R$ with gradient $p=f_x$,
\begin{equation}\label{eq:mf_Ip}
 I_p(x,z):=\int_0^1p(x+u(z-x))\cdot(z-x)\,du=f(z)-f(x).
\end{equation}
Let $X^{t,x,a}$ denote the state process under constant action $a\in\mathbb A$. For small $\Delta t>0$, applying It\^o's formula to $f$ on $[t,t+\Delta t]$ along $X^{t,x,a}$ and the reference diffusion $\mathcal X^{t,x}$, and invoking \eqref{eq:mf_Ip}, yields
\begin{align*}
 \mathbb E[I_p(x,X_{t+\Delta t}^{t,x,a})]&=\Delta t\,b(t,x,a)\cdot p(x)+\tfrac12\Delta t\operatorname{tr}(\sigma\sigma^\top p_x)(t,x)+o(\Delta t),\\
 \mathbb E[I_p(x,\mathcal X_{t+\Delta t}^{t,x})]&=\tfrac12\Delta t\operatorname{tr}(\sigma\sigma^\top p_x)(t,x)+o(\Delta t).
\end{align*}
Subtracting the second equality from the first cancels the second-order diffusion term, giving
\[
 \frac{\mathbb E[I_p(x,X_{t+\Delta t}^{t,x,a})]-\mathbb E[I_p(x,\mathcal X_{t+\Delta t}^{t,x})]}{\Delta t}
 =b(t,x,a)\cdot p(x)+o(1).
\]
Substituting this relation into \eqref{eq:mf_exactQ} for $V_x^{*,1}$ and $V_{j,x}^{*,2}$ yields
\begin{equation}\label{eq:mf_approxQ}
\begin{aligned}
 Q^{1,*}(\tau,t,y,x,a)
 &\approx\frac{\mathbb E I_{V_x^{*,1}(\tau,t,y,\cdot)}(x,X_{t+\Delta t}^{t,x,a})-\mathbb E I_{V_x^{*,1}(\tau,t,y,\cdot)}(x,\mathcal X_{t+\Delta t}^{t,x})}{\Delta t}+\delta(t-\tau)r(y,t,x,a),\\
 Q_j^{2,*}(t,x,a)
 &\approx\frac{\mathbb E I_{V_{j,x}^{*,2}(t,\cdot)}(x,X_{t+\Delta t}^{t,x,a})-\mathbb E I_{V_{j,x}^{*,2}(t,\cdot)}(x,\mathcal X_{t+\Delta t}^{t,x})}{\Delta t}.
\end{aligned}
\end{equation}
Together, \eqref{eq:mf_cont_rep} (with $t_1=T$) and \eqref{eq:mf_approxQ} form a closed system for $\Theta^*$ requiring only transition samples, reward observations, and the known problem data, entirely free of the analytical forms of $b$ and $r$. Computing the equilibrium policy $\pi^*=\pi_{\Theta^*}$ thus reduces to finding an approximate fixed point of this system. The algorithms developed in the sequel are built on this fixed-point formulation.

\begin{remark}\label{rem:mf_setting}
\begin{enumerate}
\item[(i)] The approximation \eqref{eq:mf_approxQ} queries the environment only at constant actions $a\in\mathbb A$ to obtain one-step state samples $X_{t+\Delta t}^{t,x,a}$ and reward values $r(y,t,x,a)$, whereas $\mathcal X^{t,x}$, $\nabla\mathcal X^{t,x}$, and $N^{t,x}$ in \eqref{eq:mf_cont_rep} are simulated offline using $\sigma$. Note that \eqref{eq:mf_approxQ} depends only on marginal expectations, so $X^{t,x,a}$ and $\mathcal X^{t,x}$ need not be driven by the same Brownian motion.
\item[(ii)] Assuming $\sigma, F, G, h$, and $\delta$ to be known (formalized in Assumption~\ref{assump:mf_data}(iii) below) is reasonable. Compared with the drift $b$, the control-independent diffusion coefficient $\sigma$ is much easier to estimate accurately; see \cite{ma2026learning}. Moreover, $F$ and $h$ are often given in applications as known payoff or utility functions (e.g., the payoff of a financial derivative), whereas $\delta$ and $G$ encode the agent's  time-discounting and risk preferences and are often chosen by the decision maker.
\end{enumerate}
\end{remark}

\section{Small Time Horizon}\label{subsec:mf_small}
Based on the fixed-point formulation of Section~\ref{subsec:mf_plan}, we construct and analyze a discrete-time model-free scheme when the time horizon $T$ is sufficiently small. Throughout this section, $C>0$ denotes a generic constant depending only on the problem data ($d, m, T, |\mathbb A|$, the bounds in Assumption~\ref{assump:regularity}, and $\lambda$), which may vary from line to line. The following assumption formalizes the data access discussed in Section~\ref{subsec:mf_plan} and Remark~\ref{rem:mf_setting}.

\begin{assumption}\label{assump:mf_data}
\begin{enumerate}
\item[(i)] For each query $(t,x,a,\Delta t)$ with $t+\Delta t\le T$, the environment returns an independent sample of $X_{t+\Delta t}^{t,x,a}$ under the constant action $a\in\mathbb A$, where
\[
 dX_s^{t,x,a}=b(s,X_s^{t,x,a},a)\,ds+\sigma(s,X_s^{t,x,a})\,dW_s,\qquad X_t^{t,x,a}=x.
\]
\item[(ii)] The environment returns the value $r(y,t,x,a)$ for each query $(y,t,x,a)\in\mathbb R^d\times[0,T]\times\mathbb R^d\times\mathbb A$.
\item[(iii)] The functional forms of $\sigma, F, G, h, \delta$, the parameter $\lambda$, and the action space $\mathbb A$ are known and given, while the analytical forms of the drift $b$ and the running reward $r$ are unknown.
\end{enumerate}
\end{assumption}

\begin{lemma}\label{lem:mf_regular}
Under Assumption~\ref{assump:regularity}, there exists a constant $C>0$ such that $\|\Theta^*\|^{(0)}\le C$, where
\[
 \|\Theta^*\|^{(0)} := [V_x^{*,1}]_{[0,T]}^{(0)} + \|V_x^{*,2}\|^{(0)} + \|V^{*,2}\|^{(0)} + [Q^{1,*}]_{[0,T]}^{(0)} + \|Q^{2,*}\|^{(0)},
\]
and, with a slight abuse of notation, $[Q^{1,*}]_{[0,T]}^{(0)}$ and $\|Q^{2,*}\|^{(0)}$ denote the suprema over all arguments including $a\in\mathbb A$. Moreover, for all $1\le j\le m$, $x,x',y,y'\in\mathbb R^d$, and $(\tau,t),(\tau',s)\in\Delta[0,T]$,
\begin{align}
 |V_x^{*,1}(\tau,t,y,x)-V_x^{*,1}(\tau',s,y',x')|
 &\le C\big(|x-x'|+|y-y'|+|\tau-\tau'|+\sqrt{|t-s|}\big),\label{eq:mf_reg_V1}\\
 |V_{j,x}^{*,2}(t,x)-V_{j,x}^{*,2}(s,x')|
 &\le C\big(|x-x'|+\sqrt{|t-s|}\big),\label{eq:mf_reg_V2x}\\
 |V_j^{*,2}(t,x)-V_j^{*,2}(s,x')|
 &\le C\big(|x-x'|+|t-s|\big).\label{eq:mf_reg_V2}
\end{align}
The estimate \eqref{eq:mf_reg_V1} holds for $S^1_{\Theta^*}$ and $Q^{1,*}$ uniformly in $a\in\mathbb A$, while \eqref{eq:mf_reg_V2x} holds for $S^2_{\Theta^*,j}$ and $Q_j^{2,*}$ uniformly in $a\in\mathbb A$.
\end{lemma}

The proof is deferred to the Appendix.

In implementation, rather than simulating continuous paths of the reference diffusion $\mathcal X^{t,x}$, we approximate the transition $\mathcal X_{t+\Delta t}^{t,x}$ by the single-step Euler sample $Y_{t+\Delta t}^{t,x}:=x+\sigma(t,x)\sqrt{\Delta t}\,\xi$, where $\xi\sim \mathcal N(0,I_d)$. For $f\in C^1(\mathbb R^d)$ with bounded gradient $p=f_x$, define
\begin{equation}\label{eq:mf_contrast}
\begin{aligned}
 \mathcal D_{\Delta t,t,a}p(x)
 &:=\frac{\mathbb E[I_p(x,X_{t+\Delta t}^{t,x,a})]-\mathbb E[I_p(x,Y_{t+\Delta t}^{t,x})]}{\Delta t}\\
 &=\frac{\mathbb E[f(X_{t+\Delta t}^{t,x,a})]-\mathbb E[f(Y_{t+\Delta t}^{t,x})]}{\Delta t}.
\end{aligned}
\end{equation}
As \eqref{eq:mf_contrast} involves only differences of expectations, $X_{t+\Delta t}^{t,x,a}$ and $Y_{t+\Delta t}^{t,x}$ can be sampled independently; coupling them via a common Brownian motion in the analysis entails no loss of generality and facilitates the subsequent estimates.

\begin{lemma}\label{lem:mf_contrast}
Let Assumption~\ref{assump:regularity} hold, and let $f,f'\in C^1(\mathbb R^d)$ have bounded gradients $p=f_x$ and $p'=f'_x$. There exists a constant $C>0$, independent of $\Delta t,t,x,a,p$, and $p'$, such that for all $\Delta t\in(0,T]$ and $(t,x,a)\in[0,T-\Delta t]\times\mathbb R^d\times\mathbb A$,
\[
 |\mathcal D_{\Delta t,t,a}p(x)-\mathcal D_{\Delta t,t,a}p'(x)|\le C\|p-p'\|^{(0)}.
\]
If, in addition, $p$ is Lipschitz continuous with constant $\operatorname{Lip}(p)$, then
\[
 |\mathcal D_{\Delta t,t,a}p(x)-b(t,x,a)\cdot p(x)|
 \le C\big(\|p\|^{(0)}+\operatorname{Lip}(p)\big)\sqrt{\Delta t}.
\]
\end{lemma}

The proof is deferred to the Appendix. Lemma~\ref{lem:mf_contrast} shows that $\mathcal D_{\Delta t,t,a}p(x)$ approximates $b(t,x,a)\cdot p(x)$ with an error of order $\mathcal O(\sqrt{\Delta t})$ using only the observed process $X_{t+\Delta t}^{t,x,a}$ and the sampled process $Y_{t+\Delta t}^{t,x}$. To turn the closed system \eqref{eq:mf_cont_rep} and \eqref{eq:mf_approxQ} into an implementable discrete-time scheme, we next discretize the continuous-time representations \eqref{eq:mf_cont_rep}.

Fix a global time grid $\mathcal T\subset[0,T]$. For later use in Section~\ref{subsec:mf_general}, we work on an arbitrary subinterval $[a_0,b_0]\subset[0,T]$ of length $L:=b_0-a_0$ with a uniform local grid $t_k=a_0+k\Delta t$ ($k=0,\dots,K$, $K\Delta t=L$) contained in $\mathcal T$. Evaluating the representations \eqref{eq:mf_cont_rep} at a grid node $t_k$ and state $x\in\mathbb R^d$ requires simulating a discrete approximation of $(\mathcal X^{t_k,x},\nabla\mathcal X^{t_k,x},N^{t_k,x})$ on $[t_k,b_0]$ and replacing the continuous time integrals with discrete sums. Initialized at $(t_k,x)$, the Euler discretization $(Y^{\Delta t,t_k,x}, \mathcal J^{\Delta t,t_k,x}, N^{\Delta t,t_k,x})$ for $(\mathcal X^{t_k,x},\nabla\mathcal X^{t_k,x},N^{t_k,x})$ is given by
\begin{equation}\label{eq:mf_euler}
\begin{aligned}
 Y_k^{\Delta t,t_k,x}&=x,\qquad \mathcal J_k^{\Delta t,t_k,x}=I_d,\\
 Y_{l+1}^{\Delta t,t_k,x}&=Y_l^{\Delta t,t_k,x}+\sigma(t_l,Y_l^{\Delta t,t_k,x})(W_{t_{l+1}}-W_{t_l}),\\
 \mathcal J_{l+1}^{\Delta t,t_k,x}&=\mathcal J_l^{\Delta t,t_k,x}+\sum_{v=1}^d\sigma_x^v(t_l,Y_l^{\Delta t,t_k,x})\mathcal J_l^{\Delta t,t_k,x}(W_{t_{l+1}}^v-W_{t_l}^v),\\
 N_l^{\Delta t,t_k,x}&=\frac1{t_l-t_k}\sum_{u=k}^{l-1}\big(\sigma^{-1}(t_u,Y_u^{\Delta t,t_k,x})\mathcal J_u^{\Delta t,t_k,x}\big)^\top (W_{t_{u+1}}-W_{t_u}),\qquad l>k.
\end{aligned}
\end{equation}
In particular, the single-step Euler approximation $Y_{t_k+\Delta t}^{t_k,x}$ in \eqref{eq:mf_contrast} coincides in law with $Y_{k+1}^{\Delta t,t_k,x}$. When the initial condition $(t_k,x)$ is clear from the context, we often abbreviate $(Y_l^{\Delta t,t_k,x}, \mathcal J_l^{\Delta t,t_k,x}, N_l^{\Delta t,t_k,x})$ as $(Y_l^{\Delta t}, \mathcal J_l^{\Delta t}, N_l^{\Delta t})$.

\begin{lemma}\label{lem:mf_euler}
Under Assumption~\ref{assump:regularity}, there exists a constant $C > 0$ independent of $(t_k, x)$ and $\Delta t$ such that, for all $k\in\{0,\dots,K\}$ and $x \in \mathbb R^d$,
\begin{align*}
 \mathbb E\max_{k\le l\le K}|\mathcal X_{t_l}^{t_k,x}-Y_l^{\Delta t,t_k,x}|^2 + \mathbb E\max_{k\le l\le K}|\nabla\mathcal X_{t_l}^{t_k,x}-\mathcal J_l^{\Delta t,t_k,x}|^2 &\le C\Delta t,\\
 \mathbb E\max_{k\le l\le K}|\mathcal J_l^{\Delta t,t_k,x}|^2 &\le C,
\end{align*}
and, for all $k<l\le K$,
\begin{equation*}
 \mathbb E|(t_l-t_k)(N_{t_l}^{t_k,x}-N_l^{\Delta t,t_k,x})|^2 \le C(t_l-t_k)\Delta t,\qquad
 \mathbb E|N_l^{\Delta t,t_k,x}|^2 \le \frac{C}{t_l-t_k}.
\end{equation*}
\end{lemma}

The proof is postponed to the Appendix.

We next construct a discrete counterpart of the closed system \eqref{eq:mf_cont_rep} and \eqref{eq:mf_approxQ} on $[a_0,b_0]$ using \eqref{eq:mf_euler} and $\mathcal D_{\Delta t,t,a}$. Set $\mathbb T_K:=\{t_k\}_{k=0}^{K-1}$ and $\Delta_K:=\Delta[a_0,b_0]\cap(\mathcal T\times\mathbb T_K)$. For $\Theta=(P^1,P^2,U^2,Q^1,Q^2)$ and any policy $\pi$ on $\mathbb T_K\times\mathbb R^d\times\mathbb A$, the uniform norms are defined by
\begin{equation}\label{eq:mf_norms}
\begin{aligned}
 \|P^1\|_{0,\Delta t} &:= \sup_{(\tau,t_k)\in\Delta_K,\, x,y\in\mathbb R^d} |P^1(\tau,t_k,y,x)|,\\
 \|Q^1\|_{0,\Delta t} &:= \sup_{(\tau,t_k)\in\Delta_K,\, x,y\in\mathbb R^d,\, a\in\mathbb A} |Q^1(\tau,t_k,y,x,a)|,\\
 \|P^2\|_{0,\Delta t} &:= \max_{1\le j\le m}\sup_{t_k\in\mathbb T_K,\, x\in\mathbb R^d} |P_j^2(t_k,x)|,\\
 \|U^2\|_{0,\Delta t} &:= \max_{1\le j\le m}\sup_{t_k\in\mathbb T_K,\, x\in\mathbb R^d} |U_j^2(t_k,x)|,\\
 \|Q^2\|_{0,\Delta t} &:= \max_{1\le j\le m}\sup_{t_k\in\mathbb T_K,\, x\in\mathbb R^d,\, a\in\mathbb A} |Q_j^2(t_k,x,a)|,\\
 \|\pi\|_{0,\Delta t} &:= \sup_{t_k\in\mathbb T_K,\,x\in\mathbb R^d,\,a\in\mathbb A}|\pi(t_k,x)(a)|,\\
 \|\Theta\|_{0,\Delta t} &:= \max\big\{\|P^1\|_{0,\Delta t},\,\|P^2\|_{0,\Delta t},\,\|U^2\|_{0,\Delta t},\,\|Q^1\|_{0,\Delta t},\,\|Q^2\|_{0,\Delta t}\big\}.
\end{aligned}
\end{equation}
Let $R>0$ be such that $\|\Theta^*\|^{(0)}\le R$. We define the class $\mathcal C_R$ of Borel measurable functions $\Theta$ by
\begin{equation}\label{eq:mf_candidates}
\begin{aligned}
 \mathcal C_R := \Big\{\Theta :{}& \|\Theta\|_{0,\Delta t}\le R,\\
 & P^1(\tau,t_k,y,\cdot)=f_x^1(\tau,t_k,y,\cdot) \text{ for some }f^1(\tau,t_k,y,\cdot)\in C^1(\mathbb R^d),\\
 &\qquad\qquad\qquad\qquad\qquad\qquad\qquad \forall\,(\tau,t_k)\in\Delta_K,\,y\in\mathbb R^d,\\
 & P_j^2(t_k,\cdot)=f_{j,x}^2(t_k,\cdot) \text{ for some }f_j^2(t_k,\cdot)\in C^1(\mathbb R^d),\ \forall\,t_k\in\mathbb T_K,\,1\le j\le m\Big\}.
\end{aligned}
\end{equation}
In view of $\|\Theta^*\|_{0,\Delta t}\le\|\Theta^*\|^{(0)}\le R$, Lemma~\ref{lem:mf_regular} implies that $\Theta^*\in\mathcal C_R$. Hereafter, $C_R>0$ is used to indicate that the generic constant may additionally depend on $R$.

Given bounded measurable functions $B=(g^1,g^2,g^0)$ at $t_K=b_0$ with components $g^1(\tau,y,x)$, $g_j^2(x)$, and $g_j^0(x)$, $1\le j\le m$, we define, for $\Theta\in\mathcal C_R$,
\begin{equation}\label{eq:mf_operators}
\begin{aligned}
 \Phi^1_{\Delta t,B}(\Theta)(\tau,t_k,y,x)
 &:=\mathbb E\!\bigg[(\mathcal J_K^{\Delta t,t_k,x})^\top g^1(\tau,y,Y_K^{\Delta t,t_k,x})\\
 &\qquad\qquad +\Delta t\sum_{l=k+1}^{K-1}N_l^{\Delta t,t_k,x} S^1_\Theta(\tau,t_l,y,Y_l^{\Delta t,t_k,x})\bigg],\\
 \Phi^2_{\Delta t,B,j}(\Theta)(t_k,x)
 &:=\mathbb E\!\bigg[(\mathcal J_K^{\Delta t,t_k,x})^\top g_j^2(Y_K^{\Delta t,t_k,x})
       +\Delta t\sum_{l=k+1}^{K-1}N_l^{\Delta t,t_k,x} S^2_{\Theta,j}(t_l,Y_l^{\Delta t,t_k,x})\bigg],\\
 \Lambda_{\Delta t,B,j}(\Theta)(t_k,x)
 &:=\mathbb E\!\bigg[g_j^0(Y_K^{\Delta t,t_k,x})
       +\Delta t\sum_{l=k}^{K-1}S^2_{\Theta,j}(t_l,Y_l^{\Delta t,t_k,x})\bigg],\\
 \Psi^1_{\Delta t}(P^1)(\tau,t_k,y,x,a)
 &:=\mathcal D_{\Delta t,t_k,a}[P^1(\tau,t_k,y,\cdot)](x)+\delta(t_k-\tau)r(y,t_k,x,a),\\
 \Psi^2_{\Delta t,j}(P^2)(t_k,x,a)
 &:=\mathcal D_{\Delta t,t_k,a}[P_j^2(t_k,\cdot)](x),
\end{aligned}
\end{equation}
with the convention that empty sums equal zero. Setting $\Phi^2_{\Delta t,B}=(\Phi^2_{\Delta t,B,j})_{j=1}^m$, $\Lambda_{\Delta t,B}=(\Lambda_{\Delta t,B,j})_{j=1}^m$, and $\Psi^2_{\Delta t}=(\Psi^2_{\Delta t,j})_{j=1}^m$, we formulate the learning problem on $[a_0,b_0]$ as the minimization of the loss function:
\begin{equation}\label{eq:mf_loss}
\begin{aligned}
 \mathcal L_{\Delta t,B}(\Theta):={}&\|P^1-\Phi^1_{\Delta t,B}(\Theta)\|_{0,\Delta t}
 +\|P^2-\Phi^2_{\Delta t,B}(\Theta)\|_{0,\Delta t}
 +\|U^2-\Lambda_{\Delta t,B}(\Theta)\|_{0,\Delta t}\\
 &+\|Q^1-\Psi^1_{\Delta t}(P^1)\|_{0,\Delta t}
 +\|Q^2-\Psi^2_{\Delta t}(P^2)\|_{0,\Delta t}.
\end{aligned}
\end{equation}
Under Assumption~\ref{assump:mf_data}, the operators in \eqref{eq:mf_operators} can be estimated directly from data. When $b_0=T$, $B$ is given by the terminal conditions $g^1(\tau,y,x)=F_x(\tau,y,x)$, $g_j^2(x)=h_{j,x}(x)$, and $g_j^0(x)=h_j(x)$, $1\le j\le m$. When $b_0<T$, $B$ is supplied by backward induction across subintervals, as detailed in Section~\ref{subsec:mf_general}.

The following result justifies the construction of \eqref{eq:mf_operators} as a discrete scheme to find the approximate fixed point of \eqref{eq:mf_cont_rep} and \eqref{eq:mf_approxQ}.

\begin{prop}\label{prop:mf_consistency}
Under Assumption~\ref{assump:regularity}, on an arbitrary subinterval $[a_0,b_0]\subset[0,T]$ with local grid $t_k=a_0+k\Delta t$ ($k=0,\dots,K$, $K\Delta t=b_0-a_0$), let $\Theta^*=(V_x^{*,1},\allowbreak V_x^{*,2},\allowbreak V^{*,2},\allowbreak Q^{1,*},\allowbreak Q^{2,*})$ be the equilibrium tuple associated with the classical solution $(V^{*,1},V^{*,2})$ of \eqref{eq:EEHJB}, with $(Q^{1,*},Q^{2,*})$ given by \eqref{eq:mf_exactQ}. Let $B^*=(g^{1,*},g^{2,*},g^{0,*})$ be the terminal values at $t_K=b_0$, defined by
\[
 g^{1,*}(\tau,y,x):=V_x^{*,1}(\tau,b_0,y,x),\quad
 g_j^{2,*}(x):=V_{j,x}^{*,2}(b_0,x),\quad
 g_j^{0,*}(x):=V_j^{*,2}(b_0,x),
\]
for $1\le j\le m$. Then there exists a constant $C>0$, independent of $K$, $\Delta t$, and the subinterval $[a_0,b_0]$, such that
\[
 \mathcal L_{\Delta t,B^*}(\Theta^*)\le C\sqrt{\Delta t}.
\]
Moreover, for any bounded measurable functions $B=(g^1,g^2,g^0)$ at $t_K=b_0$,
\[
 \mathcal L_{\Delta t,B}(\Theta^*)\le C(\sqrt{\Delta t}+e_B),
\]
where
\begin{equation}\label{eq:mf_eB}
\begin{aligned}
 e_B:=\max\Big\{
  &\sup_{\tau\in\mathcal T\cap[0,b_0],\,x,y\in\mathbb R^d}|g^1(\tau,y,x)-g^{1,*}(\tau,y,x)|,\\
  &\max_{1\le j\le m}\sup_{x\in\mathbb R^d}|g_j^2(x)-g_j^{2,*}(x)|,\ 
  \max_{1\le j\le m}\sup_{x\in\mathbb R^d}|g_j^0(x)-g_j^{0,*}(x)|\Big\}.
\end{aligned}
\end{equation}
\end{prop}
\begin{proof}
Throughout the proof, for a fixed $(t_k,x)\in\mathbb T_K\times\mathbb R^d$, we suppress the superscript $(t_k,x)$ on $(\mathcal X,\nabla\mathcal X,N)$ and $(Y^{\Delta t},\mathcal J^{\Delta t},N^{\Delta t})$.

\textbf{Step 1.} We first show that $\|Q^{1,*}-\Psi^1_{\Delta t}(V_x^{*,1})\|_{0,\Delta t}+\|Q^{2,*}-\Psi^2_{\Delta t}(V_x^{*,2})\|_{0,\Delta t}\le C\sqrt{\Delta t}$. For any $(\tau,t_k)\in\Delta_K$, $x,y\in\mathbb R^d$, $a\in\mathbb A$, and $1\le j\le m$, by \eqref{eq:mf_exactQ} and \eqref{eq:mf_operators}, the reward terms in $Q^{1,*}-\Psi^1_{\Delta t}(V_x^{*,1})$ cancel, leaving $b(t_k,x,a)\cdot V_x^{*,1}(\tau,t_k,y,x)-\mathcal D_{\Delta t,t_k,a}[V_x^{*,1}(\tau,t_k,y,\cdot)](x)$, and analogously $b(t_k,x,a)\cdot V_{j,x}^{*,2}(t_k,x)-\mathcal D_{\Delta t,t_k,a}[V_{j,x}^{*,2}(t_k,\cdot)](x)$ for $Q_j^{2,*}-\Psi^2_{\Delta t,j}(V_x^{*,2})$. By Lemma~\ref{lem:mf_regular}, $V_x^{*,1}(\tau,t_k,y,\cdot)$ and $V_{j,x}^{*,2}(t_k,\cdot)$ are bounded and Lipschitz continuous uniformly in $(\tau,t_k,y)$ and $j$; applying Lemma~\ref{lem:mf_contrast} and taking the $\|\cdot\|_{0,\Delta t}$-norm yields the claim.

\textbf{Step 2.} We next bound the terminal discretization errors under $B^*$. For $g^*=g^{1,*}(\tau,y,\cdot)$ or $g_j^{2,*}$ ($1\le j\le m$), adding and subtracting $(\mathcal J_K^{\Delta t})^\top g^*(\mathcal X_{b_0})$ and applying Cauchy--Schwarz yields
\begin{align*}
 &\big|\mathbb E[(\nabla\mathcal X_{b_0})^\top g^*(\mathcal X_{b_0})-(\mathcal J_K^{\Delta t})^\top g^*(Y_K^{\Delta t})]\big|\\
 &\quad \le \|g^*\|^{(0)}\big(\mathbb E|\nabla\mathcal X_{b_0}-\mathcal J_K^{\Delta t}|^2\big)^{1/2}
 +\operatorname{Lip}(g^*)\big(\mathbb E|\mathcal J_K^{\Delta t}|^2\big)^{1/2}\big(\mathbb E|\mathcal X_{b_0}-Y_K^{\Delta t}|^2\big)^{1/2}
 \le C\sqrt{\Delta t},
\end{align*}
where we used $\|g^*\|^{(0)}+\operatorname{Lip}(g^*)\le C$ from Lemma~\ref{lem:mf_regular} together with Lemma~\ref{lem:mf_euler}. Similarly, for $g_j^{0,*}$, $|\mathbb E[g_j^{0,*}(\mathcal X_{b_0})-g_j^{0,*}(Y_K^{\Delta t})]|\le \operatorname{Lip}(g_j^{0,*})(\mathbb E|\mathcal X_{b_0}-Y_K^{\Delta t}|^2)^{1/2}\le C\sqrt{\Delta t}$.

\textbf{Step 3.} Building on Steps~1 and~2, we  obtain $\mathcal L_{\Delta t,B^*}(\Theta^*)\le C\sqrt{\Delta t}$. Let $S$ denote either $S^1_{\Theta^*}(\tau,\cdot,y,\cdot)$ or $S^2_{\Theta^*,j}$ ($1\le j\le m$). For $k\le l<K$ and $t\in[t_l,t_{l+1}]$, combining Lemma~\ref{lem:mf_regular}, $\mathbb E|\mathcal X_t-\mathcal X_{t_l}|^2\le C(t-t_l)$, and Lemma~\ref{lem:mf_euler} yields
\begin{equation}\label{eq:mf_S_diff}
\begin{aligned}
 \big(\mathbb E|S(t,\mathcal X_t)-S(t_l,Y_l^{\Delta t})|^2\big)^{1/2}
 &\le C\sqrt{t-t_l}+C\big(\mathbb E|\mathcal X_t-\mathcal X_{t_l}|^2\big)^{1/2}
 +C\big(\mathbb E|\mathcal X_{t_l}-Y_l^{\Delta t}|^2\big)^{1/2}\\
 &\le C\sqrt{\Delta t}.
\end{aligned}
\end{equation}
For the running terms in $\Phi^1_{\Delta t,B^*}$ and $\Phi^2_{\Delta t,B^*}$, utilizing the discretization argument in \cite{ma2026learning}, we decompose
\begin{align*}
 &\mathbb E\int_{t_k}^{b_0}N_t S(t,\mathcal X_t)\,dt
       -\Delta t\sum_{l=k+1}^{K-1}\mathbb E\big[N_l^{\Delta t} S(t_l,Y_l^{\Delta t})\big]\\
 &\quad =\mathbb E\int_{t_k}^{t_{k+1}} N_t S(t,\mathcal X_t)\,dt
 +\sum_{l=k+1}^{K-1}\int_{t_l}^{t_{l+1}}
                     \mathbb E\big[N_t\big(S(t,\mathcal X_t)-S(t_l,Y_l^{\Delta t})\big)\big]\,dt\\
 &\qquad +\sum_{l=k+1}^{K-1}
       \mathbb E\bigg[S(t_l,Y_l^{\Delta t})
              \bigg(\int_{t_l}^{t_{l+1}}N_t\,dt
                         -\Delta t N_l^{\Delta t}\bigg)\bigg].
\end{align*}
Since $\mathbb E|N_t|\le C(t-t_k)^{-1/2}$ by \eqref{estimate_1} and $\|S\|^{(0)}\le C$, the first term is bounded by $C\int_{t_k}^{t_{k+1}}(t-t_k)^{-1/2}\,dt=2C\sqrt{\Delta t}$. By Cauchy--Schwarz and \eqref{eq:mf_S_diff}, the second term is bounded by $C\sqrt{\Delta t}\allowbreak\int_{t_{k+1}}^{b_0}(t-t_k)^{-1/2}\,dt\le 2C\sqrt{T\Delta t}$. For the third term, since $(t-t_k)N_t=\int_{t_k}^t(\sigma^{-1}(u,\mathcal X_u)\nabla\mathcal X_u)^\top\,dW_u$ is a square-integrable martingale and $S(t_l,Y_l^{\Delta t})$ is $\mathcal F_{t_l}$-measurable, the tower property gives, for $l\ge k+1$ and $t\in[t_l,t_{l+1}]$,
\[
 \mathbb E\big[S(t_l,Y_l^{\Delta t})N_t\big]
 =\frac1{t-t_k}\mathbb E\big[S(t_l,Y_l^{\Delta t})\mathbb E\big((t-t_k)N_t\mid\mathcal F_{t_l}\big)\big]
 =\frac{t_l-t_k}{t-t_k}\mathbb E\big[S(t_l,Y_l^{\Delta t})N_{t_l}\big].
\]
Integrating over $t\in[t_l,t_{l+1}]$ via Fubini's theorem using $\int_{t_l}^{t_{l+1}}(t-t_k)^{-1}\,dt=\ln(1+1/(l-k))$ and $\Delta t=(t_l-t_k)/(l-k)$ yields
\begin{align*}
 &\mathbb E\bigg[S(t_l,Y_l^{\Delta t})
       \bigg(\int_{t_l}^{t_{l+1}}N_t\,dt-\Delta t N_l^{\Delta t}\bigg)\bigg]\\
 &\quad =\mathbb E\bigg[S(t_l,Y_l^{\Delta t})\bigg(\frac{t_l-t_k}{l-k}(N_{t_l}-N_l^{\Delta t})
 +(t_l-t_k)\bigg(\ln\Big(1+\frac1{l-k}\Big)-\frac1{l-k}\bigg)N_{t_l}\bigg)\bigg].
\end{align*}
Using $0\le (l-k)^{-1}-\ln(1+1/(l-k))=\int_0^{1/(l-k)}\frac{v}{1+v}\,dv\le\frac1{2(l-k)^2}$, $\|S\|^{(0)}\le C$, Cauchy--Schwarz, \eqref{estimate_1}, Lemma~\ref{lem:mf_euler}, and $t_l-t_k=(l-k)\Delta t$, we obtain
\begin{align*}
 &\bigg|\mathbb E\bigg[S(t_l,Y_l^{\Delta t})
       \bigg(\int_{t_l}^{t_{l+1}}N_t\,dt-\Delta t N_l^{\Delta t}\bigg)\bigg]\bigg|\\
 &\quad \le \frac{C}{l-k}\big(\mathbb E|(t_l-t_k)(N_{t_l}-N_l^{\Delta t})|^2\big)^{1/2}
 +\frac{C}{2(l-k)^2}\big(\mathbb E|(t_l-t_k)N_{t_l}|^2\big)^{1/2}\\
 &\quad \le C\left(\frac{\Delta t}{\sqrt{l-k}}+\frac{\sqrt{\Delta t}}{(l-k)^{3/2}}\right).
\end{align*}
Using $\sum_{\nu=1}^{K-k-1}\nu^{-1/2}\le\int_0^{K-k-1}v^{-1/2}\,dv=2\sqrt{K-k-1}$ and $\sum_{\nu=1}^{K-k-1}\nu^{-3/2}\le 3$, summing over $l=k+1,\dots,K-1$ bounds the third term by $C(\Delta t\sqrt{K-k-1}+\sqrt{\Delta t})\le C\sqrt{\Delta t}$ (as $(K-k)\Delta t\le T$). For $\Lambda_{\Delta t,B^*}$, Fubini's theorem and \eqref{eq:mf_S_diff} yield
\[
 \bigg|\mathbb E\int_{t_k}^{b_0}S(t,\mathcal X_t)\,dt-\Delta t\sum_{l=k}^{K-1}\mathbb E\big[S(t_l,Y_l^{\Delta t})\big]\bigg|
 \le C(K-k)\Delta t\sqrt{\Delta t}\le C\sqrt{\Delta t}.
\]
Combining these estimates with Step~2 and \eqref{eq:mf_cont_rep}, together with Step~1, we arrive at $\mathcal L_{\Delta t,B^*}(\Theta^*)\le C\sqrt{\Delta t}$.

\textbf{Step 4.} Finally, we show that $\mathcal L_{\Delta t,B}(\Theta^*)\le C(\sqrt{\Delta t}+e_B)$ for any bounded measurable $B=(g^1,g^2,g^0)$ at $t_K=b_0$. Since $B$ enters \eqref{eq:mf_operators} only through the terminal terms at $t_K$, the bound $\mathbb E|\mathcal J_K^{\Delta t}|\le C$ from Lemma~\ref{lem:mf_euler} gives $\|\Phi^1_{\Delta t,B}(\Theta^*)-\Phi^1_{\Delta t,B^*}(\Theta^*)\|_{0,\Delta t}+\|\Phi^2_{\Delta t,B}(\Theta^*)-\Phi^2_{\Delta t,B^*}(\Theta^*)\|_{0,\Delta t}+\|\Lambda_{\Delta t,B}(\Theta^*)-\Lambda_{\Delta t,B^*}(\Theta^*)\|_{0,\Delta t}\le Ce_B$. By the triangle inequality, it holds that $\mathcal L_{\Delta t,B}(\Theta^*)\le\mathcal L_{\Delta t,B^*}(\Theta^*)+Ce_B\le C(\sqrt{\Delta t}+e_B)$, completing the proof.
\end{proof}

We next establish the stability result for the policy in \eqref{eq:mf_policy} and the operators in \eqref{eq:mf_operators} with respect to $\Theta$.

\begin{lemma}\label{lem:mf_stability}
Under Assumption~\ref{assump:regularity}, on an arbitrary subinterval $[a_0,b_0]\subset[0,T]$ of length $L:=b_0-a_0$ with local grid $t_k=a_0+k\Delta t$ ($k=0,\dots,K$, $K\Delta t=L$), let $R>0$ and $\Theta,\Theta'\in\mathcal C_R$. For $\Theta=(P^1,P^2,U^2,Q^1,Q^2)$ and $\Theta'=(P^{1\prime},P^{2\prime},U^{2\prime},Q^{1\prime},Q^{2\prime})$, define
\begin{align*}
 d_P &:=\|P^1-P^{1\prime}\|_{0,\Delta t}+\|P^2-P^{2\prime}\|_{0,\Delta t},\\
 d_Q &:=\|Q^1-Q^{1\prime}\|_{0,\Delta t}+\|Q^2-Q^{2\prime}\|_{0,\Delta t},\\
 d_U &:=\|U^2-U^{2\prime}\|_{0,\Delta t}.
\end{align*}
There exist constants $C_R>0$ and $C>0$, independent of $K,\Delta t$, and $L$, such that for any bounded measurable terminal condition $B$,
\begin{align*}
 \|\pi_\Theta-\pi_{\Theta'}\|_{0,\Delta t}&\le C_R(d_Q+d_U),\\
 \|\Phi^1_{\Delta t,B}(\Theta)-\Phi^1_{\Delta t,B}(\Theta')\|_{0,\Delta t}
 +\|\Phi^2_{\Delta t,B}(\Theta)-\Phi^2_{\Delta t,B}(\Theta')\|_{0,\Delta t}&\le C_R\sqrt L(d_Q+d_U),\\
 \|\Lambda_{\Delta t,B}(\Theta)-\Lambda_{\Delta t,B}(\Theta')\|_{0,\Delta t}&\le C_RL(d_Q+d_U),\\
 \|\Psi^1_{\Delta t}(P^1)-\Psi^1_{\Delta t}(P^{1\prime})\|_{0,\Delta t}
 +\|\Psi^2_{\Delta t}(P^2)-\Psi^2_{\Delta t}(P^{2\prime})\|_{0,\Delta t}&\le Cd_P.
\end{align*}
\end{lemma}
\begin{proof}
\textbf{Step 1.} We first show that $\|\pi_\Theta-\pi_{\Theta'}\|_{0,\Delta t}\le C_R(d_Q+d_U)$. By \eqref{eq:mf_candidates}, $|U^2(t_k,x)|\vee|U^{2\prime}(t_k,x)|\le\sqrt mR$. Under Assumption~\ref{assump:regularity}(iii), set $G_R:=\sup_{t\in[0,T],\,x\in\mathbb R^d,\,|z|\le\sqrt mR}(|G_z(t,x,z)|+|G_{zz}(t,x,z)|)<\infty$. By \eqref{eq:mf_policy}, $|q_\Theta(t_k,x,a)|\vee|q_{\Theta'}(t_k,x,a)|\le R+mR G_R=:M_R$. Using the mean value theorem for $G_z$ on $\{|z|\le\sqrt mR\}$ gives $|G_z(t_k,x,U^2(t_k,x))-G_z(t_k,x,U^{2\prime}(t_k,x))|\le \sqrt m G_R d_U$; together with $|Q^{2\prime}(t_k,x,a)|\le\sqrt mR$, this yields
\[
 |q_\Theta(t_k,x,a)-q_{\Theta'}(t_k,x,a)|
 \le \|Q^1-Q^{1\prime}\|_{0,\Delta t}+\sqrt m G_R\|Q^2-Q^{2\prime}\|_{0,\Delta t}+mR G_R d_U
 \le C_R(d_Q+d_U).
\]
Setting $\mathcal Z_\Theta(t_k,x):=\int_{\mathbb A}e^{q_\Theta(t_k,x,a)/\lambda}\,da$ (and analogously $\mathcal Z_{\Theta'}$), $|q_\Theta|\vee|q_{\Theta'}|\le M_R$ yields $|\mathbb A|e^{-M_R/\lambda}\le \mathcal Z_\Theta,\mathcal Z_{\Theta'}\le|\mathbb A|e^{M_R/\lambda}$ and
\[
 \frac{e^{-2M_R/\lambda}}{|\mathbb A|}\le\pi_\Theta(t_k,x)(a),\,\pi_{\Theta'}(t_k,x)(a)\le\frac{e^{2M_R/\lambda}}{|\mathbb A|}.
\]
Applying the mean value theorem to $u\mapsto e^{u/\lambda}$ on $[-M_R,M_R]$ bounds $|e^{q_\Theta/\lambda}-e^{q_{\Theta'}/\lambda}|\le\frac{e^{M_R/\lambda}}{\lambda}|q_\Theta-q_{\Theta'}|$ and $|\mathcal Z_\Theta-\mathcal Z_{\Theta'}|\le\frac{|\mathbb A|e^{M_R/\lambda}}{\lambda}\sup_{a'\in\mathbb A}|q_\Theta(t_k,x,a')-q_{\Theta'}(t_k,x,a')|$, so
\begin{align*}
 &|\pi_\Theta(t_k,x)(a)-\pi_{\Theta'}(t_k,x)(a)|\\
 &\quad \le\frac{|e^{q_\Theta(t_k,x,a)/\lambda}-e^{q_{\Theta'}(t_k,x,a)/\lambda}|}{\mathcal Z_\Theta(t_k,x)}
 +\frac{e^{q_{\Theta'}(t_k,x,a)/\lambda}|\mathcal Z_\Theta(t_k,x)-\mathcal Z_{\Theta'}(t_k,x)|}{\mathcal Z_\Theta(t_k,x)\mathcal Z_{\Theta'}(t_k,x)}\\
 &\quad \le C_R\sup_{a'\in\mathbb A}|q_\Theta(t_k,x,a')-q_{\Theta'}(t_k,x,a')|
 \le C_R(d_Q+d_U).
\end{align*}
Taking the supremum proves the first assertion.

\textbf{Step 2.} Building on Step~1, we next bound $\Phi^1_{\Delta t,B}$ and $\Phi^2_{\Delta t,B}$. Since $\pi_\Theta$ and $\pi_{\Theta'}$ take values in $[e^{-2M_R/\lambda}/|\mathbb A|,e^{2M_R/\lambda}/|\mathbb A|]$, applying the mean value theorem to $z\mapsto z\ln z$ on this interval and integrating over $\mathbb A$ gives $|\mathcal H(\pi_\Theta(t_k,x))-\mathcal H(\pi_{\Theta'}(t_k,x))|\le C_R\|\pi_\Theta-\pi_{\Theta'}\|_{0,\Delta t}$. From \eqref{eq:mf_S}, using $\int_{\mathbb A}\pi_\Theta(t_k,x)(a)\,da=1$, $\|Q^{1\prime}\|_{0,\Delta t}\le R$, and Step~1,
\begin{align*}
 |S^1_\Theta(\tau,t_k,y,x)-S^1_{\Theta'}(\tau,t_k,y,x)|
 &\le \|Q^1-Q^{1\prime}\|_{0,\Delta t}+(R|\mathbb A|+\lambda\|\delta\|^{(0)}C_R)\|\pi_\Theta-\pi_{\Theta'}\|_{0,\Delta t}\\
 &\le C_R(d_Q+d_U),
\end{align*}
and identically, uniformly in $(t_k,x)$ and $1\le j\le m$,
\begin{equation}\label{eq:mf_S2}
 |S^2_{\Theta,j}(t_k,x)-S^2_{\Theta',j}(t_k,x)|\le C_R(d_Q+d_U).
\end{equation}
The terminal term in \eqref{eq:mf_operators} cancels in $\Phi^1_{\Delta t,B}(\Theta)-\Phi^1_{\Delta t,B}(\Theta')$. By Lemma~\ref{lem:mf_euler}, $\mathbb E|N_l^{\Delta t}|\le C(t_l-t_k)^{-1/2}$, and $\Delta t\sum_{l=k+1}^{K-1}(t_l-t_k)^{-1/2}=\sqrt{\Delta t}\sum_{\nu=1}^{K-k-1}\nu^{-1/2}\le\sqrt{\Delta t}\int_0^{K-k-1}u^{-1/2}\,du\le 2\sqrt L$, so
\begin{align*}
 |\Phi^1_{\Delta t,B}(\Theta)(\tau,t_k,y,x)-\Phi^1_{\Delta t,B}(\Theta')(\tau,t_k,y,x)|
 &\le C_R(d_Q+d_U)\Delta t\sum_{l=k+1}^{K-1}(t_l-t_k)^{-1/2}\\
 &\le C_R\sqrt L(d_Q+d_U).
\end{align*}
The bound for $\Phi^2_{\Delta t,B,j}$ follows in the same fashion from \eqref{eq:mf_S2}, establishing the second assertion.

\textbf{Step 3.} Using \eqref{eq:mf_S2}, we now bound $\Lambda_{\Delta t,B}$. Canceling the terminal term in \eqref{eq:mf_operators} and using $(K-k)\Delta t=b_0-t_k\le L$ gives
\begin{align*}
 |\Lambda_{\Delta t,B,j}(\Theta)(t_k,x)-\Lambda_{\Delta t,B,j}(\Theta')(t_k,x)|
 &\le\Delta t\sum_{l=k}^{K-1}\mathbb E|S^2_{\Theta,j}(t_l,Y_l^{\Delta t})-S^2_{\Theta',j}(t_l,Y_l^{\Delta t})|\\
 &\le C_RL(d_Q+d_U),
\end{align*}
which yields the third assertion.

\textbf{Step 4.} Finally, we establish the bound on $\Psi^1_{\Delta t}$ and $\Psi^2_{\Delta t}$. The reward term cancels in $\Psi^1_{\Delta t}(P^1)-\Psi^1_{\Delta t}(P^{1\prime})$. By \eqref{eq:mf_candidates} and Lemma~\ref{lem:mf_contrast}, $|\Psi^1_{\Delta t}(P^1)(\tau,t_k,y,x,a)-\Psi^1_{\Delta t}(P^{1\prime})(\tau,t_k,y,x,a)|\le C\|P^1-P^{1\prime}\|_{0,\Delta t}$ and $|\Psi^2_{\Delta t,j}(P^2)(t_k,x,a)-\Psi^2_{\Delta t,j}(P^{2\prime})(t_k,x,a)|\le C\|P^2-P^{2\prime}\|_{0,\Delta t}$. Taking suprema and summing proves the final assertion.
\end{proof}

Combining Proposition~\ref{prop:mf_consistency} with Lemma~\ref{lem:mf_stability} yields the main result of this section.

\begin{theorem}\label{thm:mf_local}
Under Assumption~\ref{assump:regularity}, let $R>0$ be such that $\|\Theta^*\|^{(0)}\le R$. There exist constants $L_0\in(0,1]$ and $C_R>0$, independent of $K,\Delta t$, and $B$, such that on any subinterval $[a_0,b_0]$ of length $L:=b_0-a_0\le L_0$, for any bounded measurable terminal condition $B=(g^1,g^2,g^0)$ and every $\Theta\in\mathcal C_R$, we have
\begin{equation}\label{eq:mf_localerror}
 \|\Theta-\Theta^*\|_{0,\Delta t}+\|\pi_\Theta-\pi^*\|_{0,\Delta t}
 \le C_R\big(\mathcal L_{\Delta t,B}(\Theta)+e_B+\sqrt{\Delta t}\big),
\end{equation}
where $\pi_\Theta$ is the policy defined by \eqref{eq:mf_policy}, and $e_B$ is the terminal error defined in \eqref{eq:mf_eB}. Furthermore,
\begin{equation}\label{eq:mf_inf_bound}
 \inf_{\Theta\in\mathcal C_R}\mathcal L_{\Delta t,B}(\Theta)\le C_R(e_B+\sqrt{\Delta t}),
\end{equation}
and for every $\varepsilon>0$, any $\varepsilon$-minimizer $\Theta^\varepsilon\in\mathcal C_R$ of $\mathcal L_{\Delta t,B}$ satisfies
\begin{equation}\label{eq:mf_eps_bound}
 \|\Theta^\varepsilon-\Theta^*\|_{0,\Delta t}+\|\pi_{\Theta^\varepsilon}-\pi^*\|_{0,\Delta t}
 \le C_R(e_B+\sqrt{\Delta t}+\varepsilon).
\end{equation}
In particular, if $T\le L_0$, taking $[a_0,b_0]=[0,T]$ with the terminal condition $B^*=(F_x,h_x,h)$, for every $\varepsilon>0$, if $\sqrt{\Delta t}\le\varepsilon$, then any $\varepsilon$-minimizer $\Theta^\varepsilon\in\mathcal C_R$ of $\mathcal L_{\Delta t,B^*}$ satisfies
\begin{equation}\label{eq:mf_small_T}
 \|\Theta^\varepsilon-\Theta^*\|_{0,\Delta t}+\|\pi_{\Theta^\varepsilon}-\pi^*\|_{0,\Delta t}\le C_R\varepsilon.
\end{equation}
\end{theorem}
\begin{proof}
For $\Theta=(P^1,P^2,U^2,Q^1,Q^2)\in\mathcal C_R$, set $e_P:=\|P^1-V_x^{*,1}\|_{0,\Delta t}+\|P^2-V_x^{*,2}\|_{0,\Delta t}$, $e_Q:=\|Q^1-Q^{1,*}\|_{0,\Delta t}+\|Q^2-Q^{2,*}\|_{0,\Delta t}$, and $e_U:=\|U^2-V^{*,2}\|_{0,\Delta t}$.

\textbf{Step 1.} We first estimate $e_P$, $e_U$, and $e_Q$. By the triangle inequality, for $i=1,2$,
\begin{align*}
 &\|P^i-V_x^{*,i}\|_{0,\Delta t}\\
 &\quad \le \|P^i-\Phi^i_{\Delta t,B}(\Theta)\|_{0,\Delta t}
 +\|\Phi^i_{\Delta t,B}(\Theta)-\Phi^i_{\Delta t,B}(\Theta^*)\|_{0,\Delta t}
 +\|\Phi^i_{\Delta t,B}(\Theta^*)-V_x^{*,i}\|_{0,\Delta t}.
\end{align*}
Summing over $i=1,2$ and bounding the three resulting terms by \eqref{eq:mf_loss}, Lemma~\ref{lem:mf_stability} (as $\Theta,\Theta^*\in\mathcal C_R$), and Proposition~\ref{prop:mf_consistency}, respectively, we deduce that
\begin{equation}\label{eq:mf_eP_bound}
 e_P \le \mathcal L_{\Delta t,B}(\Theta) + C_R\sqrt L(e_Q+e_U) + C(e_B+\sqrt{\Delta t}).
\end{equation}
Applying the same argument with $\Lambda_{\Delta t,B}$ for $e_U$ and with $(\Psi^1_{\Delta t},\Psi^2_{\Delta t})$ for $e_Q$ yields
\begin{align}
 e_U &\le \mathcal L_{\Delta t,B}(\Theta)+C_RL(e_Q+e_U)+C(e_B+\sqrt{\Delta t}),\label{eq:mf_eU_bound}\\
 e_Q &\le \mathcal L_{\Delta t,B}(\Theta)+Ce_P+C\sqrt{\Delta t}.\label{eq:mf_eQ_bound}
\end{align}
Here \eqref{eq:mf_eQ_bound} contains no $e_B$ term because $\Psi^1_{\Delta t}$ and $\Psi^2_{\Delta t}$ are independent of $B$, so Proposition~\ref{prop:mf_consistency} applies with $B^*$.

\textbf{Step 2.} Building on \eqref{eq:mf_eP_bound}--\eqref{eq:mf_eQ_bound}, we next prove \eqref{eq:mf_localerror}. Substituting \eqref{eq:mf_eP_bound} into \eqref{eq:mf_eQ_bound} gives $e_Q \le C_R(\mathcal L_{\Delta t,B}(\Theta)+e_B+\sqrt{\Delta t})+C_R\sqrt L(e_Q+e_U)$. Adding \eqref{eq:mf_eU_bound} and using $L\le\sqrt L$ for $L\in(0,1]$ yields, for a constant $\widetilde C_R>0$ independent of $K,\Delta t,L$, and $B$,
\begin{align*}
 e_Q+e_U
 &\le C_R\big(\mathcal L_{\Delta t,B}(\Theta)+e_B+\sqrt{\Delta t}\big)+C_R(\sqrt L+L)(e_Q+e_U)\\
 &\le C_R\big(\mathcal L_{\Delta t,B}(\Theta)+e_B+\sqrt{\Delta t}\big)+\widetilde C_R\sqrt L(e_Q+e_U).
\end{align*}
Choosing $L_0\in(0,1]$ such that $\widetilde C_R\sqrt{L_0}\le 1/2$, for any $L\le L_0$ we absorb the last term onto the left-hand side to obtain
\begin{equation}\label{eq:mf_eQU_bound}
 e_Q+e_U\le C_R\big(\mathcal L_{\Delta t,B}(\Theta)+e_B+\sqrt{\Delta t}\big).
\end{equation}
Substituting \eqref{eq:mf_eQU_bound} back into \eqref{eq:mf_eP_bound} (using $L\le 1$) yields $e_P\le C_R(\mathcal L_{\Delta t,B}(\Theta)+e_B+\sqrt{\Delta t})$. In light of $\|\Theta-\Theta^*\|_{0,\Delta t}\le e_P+e_Q+e_U$ by \eqref{eq:mf_norms} and $\|\pi_\Theta-\pi^*\|_{0,\Delta t}\le C_R(e_Q+e_U)$ by Lemma~\ref{lem:mf_stability}, we obtain \eqref{eq:mf_localerror}.

\textbf{Step 3.} Finally, we establish \eqref{eq:mf_inf_bound}--\eqref{eq:mf_small_T}. As $\Theta^*\in\mathcal C_R$, Proposition~\ref{prop:mf_consistency} gives
\[
 \inf_{\Theta\in\mathcal C_R}\mathcal L_{\Delta t,B}(\Theta)\le\mathcal L_{\Delta t,B}(\Theta^*)\le C_R(e_B+\sqrt{\Delta t}),
\]
which proves \eqref{eq:mf_inf_bound}. Any $\varepsilon$-minimizer $\Theta^\varepsilon\in\mathcal C_R$ satisfies $\mathcal L_{\Delta t,B}(\Theta^\varepsilon)\le\inf_{\Theta\in\mathcal C_R}\mathcal L_{\Delta t,B}(\Theta)+\varepsilon\le C_R(e_B+\sqrt{\Delta t})+\varepsilon$, and substituting this into \eqref{eq:mf_localerror} yields \eqref{eq:mf_eps_bound}. When $T\le L_0$, setting $[a_0,b_0]=[0,T]$ and $B^*=(F_x,h_x,h)$ gives $e_{B^*}=0$; for $\sqrt{\Delta t}\le\varepsilon$, \eqref{eq:mf_eps_bound} reduces to \eqref{eq:mf_small_T}.
\end{proof}

\section{General Time Horizon}\label{subsec:mf_general}
In this section, we extend the local analysis of Theorem~\ref{thm:mf_local} to an arbitrary finite horizon $T>0$. To this end, we solve successive short-horizon problems by backward induction, using the learned functions from each subinterval as the terminal condition for the preceding one. Owing to time inconsistency, the non-local reference variables $(\tau,y)$ are preserved globally across subintervals: for any grid node $t_k\in[T_i,T_{i+1}]$, the reference time $\tau$ varies over $\mathcal T\cap[0,t_k]$ rather than being restricted to $[T_i,T_{i+1}]$.

Fix a partition $0=T_0<T_1<\cdots<T_S=T$ such that $T_{i+1}-T_i\le L_0$ for each $i=0,\dots,S-1$, where $L_0\in(0,1]$ is the constant from Theorem~\ref{thm:mf_local}. Each subinterval $[T_i,T_{i+1}]$ carries a uniform local grid $t_{i,k}:=T_i+k\Delta t_i$, $k=0,\dots,K_i$, with step size $\Delta t_i:=(T_{i+1}-T_i)/K_i$ and grid nodes $\mathbb T_{K_i}:=\{T_i+k\Delta t_i\}_{k=0}^{K_i-1}\subset[T_i,T_{i+1})$. The global time grid is defined by $\mathcal T:=\bigcup_{i=0}^{S-1}\{T_i+k\Delta t_i:k=0,\dots,K_i\}$. Then $\{\mathbb T_{K_i}\}_{i=0}^{S-1}$ forms a disjoint partition of $\mathcal T\setminus\{T\}$.

We proceed by backward induction on $i=S-1,\dots,0$. On the final subinterval $[T_{S-1},T]$, the terminal condition at $T$ is given by $B_{S-1}:=(F_x,h_x,h)$. On each preceding subinterval $[T_i,T_{i+1}]$, $i=0,\dots,S-2$, the terminal condition $B_i=(g_i^1,g_i^2,g_i^0)$ at $t=T_{i+1}$ is transferred from the learned functions $(\widehat P_{i+1}^1,\widehat P_{i+1}^2,\widehat U_{i+1}^2)$ on $[T_{i+1},T_{i+2}]$ via
\begin{equation}\label{eq:mf_transfer}
\begin{aligned}
 g_i^1(\tau,y,x)&:=\widehat P_{i+1}^1(\tau,T_{i+1},y,x),\\
 g_{i,j}^2(x)&:=\widehat P_{i+1,j}^2(T_{i+1},x),\\
 g_{i,j}^0(x)&:=\widehat U_{i+1,j}^2(T_{i+1},x),
\end{aligned}
\end{equation}
for $\tau\in\mathcal T\cap[0,T_{i+1}]$, $y,x\in\mathbb R^d$, and $1\le j\le m$. Let $\widehat\pi_i:=\pi_{\widehat\Theta_i}$ be the Gibbs policy induced by $\widehat\Theta_i$ via \eqref{eq:mf_policy}. The assembled policy $\widehat\pi$ and candidate tuple $\widehat\Theta$ on $\mathcal T\setminus\{T\}$ are defined by $\widehat\pi(t,x):=\widehat\pi_i(t,x)$ and $\widehat\Theta:=\widehat\Theta_i$ for $t\in\mathbb T_{K_i}$, $0\le i<S$. We evaluate their approximation errors in the uniform grid norms
\begin{align*}
 \|\widehat\pi-\pi^*\|_{0,\mathcal T}&:=\max_{0\le i<S}\|\widehat\pi_i-\pi^*\|_{0,\Delta t_i},\\
 \|\widehat\Theta-\Theta^*\|_{0,\mathcal T}&:=\max_{0\le i<S}\|\widehat\Theta_i-\Theta^*\|_{0,\Delta t_i},
\end{align*}
where each $\|\cdot\|_{0,\Delta t_i}$ is the local uniform grid norm defined by \eqref{eq:mf_norms} on $[T_i,T_{i+1}]$ with step size $\Delta t_i$.
The following theorem establishes the global error estimate by propagating the terminal condition errors backward through the partition.

\begin{theorem}\label{thm:mf_global}
Under the hypotheses of Theorem~\ref{thm:mf_local}, fix a partition $0=T_0<T_1<\cdots<T_S=T$ with $T_{i+1}-T_i\le L_0$ for each $i=0,\dots,S-1$. For each $i=0,\dots,S-1$, suppose that $\widehat\Theta_i\in\mathcal C_R$ is an $\varepsilon_i$-minimizer of the loss $\mathcal L_{\Delta t_i,B_i}$ on $[T_i,T_{i+1}]$, where $B_{S-1}:=(F_x,h_x,h)$ at $T$, and $B_i$ is defined by \eqref{eq:mf_transfer} for $i=0,\dots,S-2$. Then there exists a constant $C_{S,R}>0$, independent of $\{\Delta t_i\}_{i=0}^{S-1}$ and $\{\varepsilon_i\}_{i=0}^{S-1}$, such that
\[
 \|\widehat\pi-\pi^*\|_{0,\mathcal T}
 +\|\widehat\Theta-\Theta^*\|_{0,\mathcal T}
 \le C_{S,R}\left(\max_{0\le i<S}\sqrt{\Delta t_i}+\max_{0\le i<S}\varepsilon_i\right).
\]
\end{theorem}

\begin{proof}
For each $i=0,\dots,S-1$, set $E_i:=\|\widehat\Theta_i-\Theta^*\|_{0,\Delta t_i}$ and $e_{\pi,i}:=\|\widehat\pi_i-\pi^*\|_{0,\Delta t_i}$. Applying \eqref{eq:mf_eps_bound} on $[T_i,T_{i+1}]$ yields $E_i+e_{\pi,i}\le C_R(e_{B_i}+\sqrt{\Delta t_i}+\varepsilon_i)$. It follows from $B_{S-1}=(F_x,h_x,h)$ that $e_{B_{S-1}}=0$ while \eqref{eq:mf_transfer} and \eqref{eq:mf_eB} imply $e_{B_i}\le E_{i+1}$ for $0\le i\le S-2$. Setting $E_S:=0$ gives
\[
 E_i+e_{\pi,i}\le C_R E_{i+1}+C_R\big(\sqrt{\Delta t_i}+\varepsilon_i\big),\qquad 0\le i<S.
\]
As $e_{\pi,i}\ge 0$, iterating $E_i\le C_R E_{i+1}+C_R(\sqrt{\Delta t_i}+\varepsilon_i)$ backward from $i=S-1$ yields $E_i\le\sum_{j=i}^{S-1}C_R^{j-i+1}(\sqrt{\Delta t_j}+\varepsilon_j)$, and substituting this bound for $E_{i+1}$ back into the preceding inequality, we obtain
\[
 E_i+e_{\pi,i}\le\sum_{j=i}^{S-1}C_R^{j-i+1}\big(\sqrt{\Delta t_j}+\varepsilon_j\big),\qquad 0\le i<S.
\]
Taking the maximum over $0\le i<S$ yields the claimed estimate with $C_{S,R}:=2\sum_{k=1}^S C_R^k$.
\end{proof}

\section{Numerical Experiments}\label{subsec:mf_numerical}
Based on the theoretical results in Sections~\ref{subsec:mf_small} and \ref{subsec:mf_general}, we present in this section an implementable model-free learning algorithm and illustrate its performance in a finite-horizon retirement withdrawal problem. Recall that Theorem~\ref{thm:mf_local} bounds the local approximation error in terms of the loss function \eqref{eq:mf_loss}, the terminal error $e_B$, and $\sqrt{\Delta t}$, and Theorem~\ref{thm:mf_global} extends this bound over a partition of $[0,T]$ using approximate minimizers of \eqref{eq:mf_loss} on each subinterval. To implement this scheme numerically, we parameterize $\Theta$ by neural networks, approximate expectations and action integrals by empirical averages and numerical quadrature, and minimize a smooth approximation of \eqref{eq:mf_loss}.

\subsection{Model-Free Learning Algorithm}\label{subsec:mf_alg}
Adopting the partition $0=T_0<T_1<\cdots<T_S=T$, local grids $\mathbb T_{K_i}$, global grid $\mathcal T$, and backward induction procedure in Section~\ref{subsec:mf_general}, we now detail the numerical training on a generic subinterval $[a_0,b_0]=[T_i,T_{i+1}]$ with local grid $\mathbb T_K=\{t_k\}_{k=0}^{K-1}$ and terminal condition $B=(g^1,g^2,g^0)$ at $t_K=b_0$ (suppressing the subinterval index $i$). To preserve the gradient structure of $V_x^{*,1}$ and $V_{j,x}^{*,2}$, we set $P_\theta^1:=(f_\theta^1)_x$ and $P_{\theta,j}^2:=(f_{\theta,j}^2)_x$ ($1\le j\le m$) for neural networks $f_\theta^1(\tau,t,y,x)$ and $f_\theta^2:=(f_{\theta,j}^2(t,x))_{j=1}^m$. The remaining components $U_\theta^2:=(U_{\theta,j}^2)_{j=1}^m$, $Q_\theta^1$, and $Q_\theta^2:=(Q_{\theta,j}^2)_{j=1}^m$ are represented directly by neural networks, and we set $\Theta_\theta:=(P_\theta^1,P_\theta^2,U_\theta^2,Q_\theta^1,Q_\theta^2)$, where $\theta$ denotes the parameter vector.

For $(\tau,t_k,y,x,a)$ with $k<K$ and $\tau\in\mathcal T\cap[0,t_k]$, let $X^{(v)}$ ($v=1,\dots,N_X$) be independent environment samples of $X_{t_k+\Delta t}^{t_k,x,a}$, and let $Y^{(v)}=x+\sigma(t_k,x)\sqrt{\Delta t}\,\xi^{(v)}$ ($v=1,\dots,N_Y$, $\xi^{(v)}\sim\mathcal N(0,I_d)$) be independent single-step Euler samples of $Y_{t_k+\Delta t}^{t_k,x}$. In view of \eqref{eq:mf_contrast}, we approximate $\mathcal D_{\Delta t,t_k,a}[P_\theta^1(\tau,t_k,y,\cdot)](x)$ by
\begin{equation}\label{eq:mf_empcontrast}
\begin{aligned}
 \widehat{\mathcal D}P_\theta^1(\tau,t_k,y,x,a)
 :=\frac1{\Delta t}\bigg\{&
 \frac1{N_X}\sum_{v=1}^{N_X}\big[f_\theta^1(\tau,t_k,y,X^{(v)})-f_\theta^1(\tau,t_k,y,x)\big]\\
 &-\frac1{N_Y}\sum_{v=1}^{N_Y}\big[f_\theta^1(\tau,t_k,y,Y^{(v)})-f_\theta^1(\tau,t_k,y,x)\big]\bigg\},
\end{aligned}
\end{equation}
and define $\widehat{\mathcal D}P_{\theta,j}^2(t_k,x,a)$ analogously using $f_{\theta,j}^2(t_k,\cdot)$. The empirical counterparts of $\Psi^1_{\Delta t}$ and $\Psi_{\Delta t,j}^2$ in \eqref{eq:mf_operators} are $\widehat\Psi^1(\tau,t_k,y,x,a):=\widehat{\mathcal D}P_\theta^1(\tau,t_k,y,x,a)+\delta(t_k-\tau)r(y,t_k,x,a)$ and $\widehat\Psi_j^2(t_k,x,a):=\widehat{\mathcal D}P_{\theta,j}^2(t_k,x,a)$, where $r(y,t_k,x,a)$ is queried from the environment.

The remaining operators in \eqref{eq:mf_operators} are approximated over $N_W$ independent realizations of \eqref{eq:mf_euler}:
\begin{equation}\label{eq:mf_empphi}
\begin{aligned}
 \widehat\Phi^1(\tau,t_k,y,x)
 &:=\frac1{N_W}\sum_{v=1}^{N_W}\bigg[(\mathcal J_K^{\Delta t,(v)})^\top g^1(\tau,y,Y_K^{\Delta t,(v)})\\
 &\qquad\qquad\qquad +\Delta t\sum_{l=k+1}^{K-1}N_l^{\Delta t,(v)}S^1_{\Theta_\theta}(\tau,t_l,y,Y_l^{\Delta t,(v)})\bigg],\\
 \widehat\Phi_j^2(t_k,x)
 &:=\frac1{N_W}\sum_{v=1}^{N_W}\bigg[(\mathcal J_K^{\Delta t,(v)})^\top g_j^2(Y_K^{\Delta t,(v)})
 +\Delta t\sum_{l=k+1}^{K-1}N_l^{\Delta t,(v)}S^2_{\Theta_\theta,j}(t_l,Y_l^{\Delta t,(v)})\bigg],\\
 \widehat\Lambda_j(t_k,x)
 &:=\frac1{N_W}\sum_{v=1}^{N_W}\bigg[g_j^0(Y_K^{\Delta t,(v)})
 +\Delta t\sum_{l=k}^{K-1}S^2_{\Theta_\theta,j}(t_l,Y_l^{\Delta t,(v)})\bigg],
\end{aligned}
\end{equation}
for $1\le j\le m$. To evaluate $S^1_{\Theta_\theta}$ and $S^2_{\Theta_\theta}$ in \eqref{eq:mf_S}, we discretize $\mathbb A$ via a quadrature rule $(a_v,\varpi_v)_{v=1}^{N_A}$ with weights $\varpi_v>0$ and set
\begin{equation}\label{eq:mf_quad_prob}
\begin{aligned}
 \mathcal Z_A(t,x)&:=\sum_{v=1}^{N_A}\varpi_v\exp(q_{\Theta_\theta}(t,x,a_v)/\lambda),\\
 p_v(t,x)&:=\frac{\varpi_v\exp(q_{\Theta_\theta}(t,x,a_v)/\lambda)}{\mathcal Z_A(t,x)}.
\end{aligned}
\end{equation}
Substituting $p_v(t,x)/\varpi_v$ for $\pi_{\Theta_\theta}(t,x)(a_v)$ in the quadrature rule, we approximate $\mathcal H(\pi_{\Theta_\theta}(t,x))$ by
\begin{equation}\label{eq:mf_quad_H}
 \mathcal H_A(t,x):=-\sum_{v=1}^{N_A}p_v(t,x)\ln(p_v(t,x)/\varpi_v)
 =\ln\mathcal Z_A(t,x)-\lambda^{-1}\sum_{v=1}^{N_A}p_v(t,x)q_{\Theta_\theta}(t,x,a_v),
\end{equation}
and approximate $S^1_{\Theta_\theta}, S^2_{\Theta_\theta}$ in \eqref{eq:mf_S} by
\begin{equation}\label{eq:mf_quad_S}
\begin{aligned}
 S^1_{\Theta_\theta}(\tau,t,y,x)
 &\approx\sum_{v=1}^{N_A}p_v(t,x)Q_\theta^1(\tau,t,y,x,a_v)+\delta(t-\tau)\lambda\mathcal H_A(t,x),\\
 S^2_{\Theta_\theta,j}(t,x)
 &\approx\sum_{v=1}^{N_A}p_v(t,x)Q_{\theta,j}^2(t,x,a_v),
\end{aligned}
\end{equation}
for $1\le j\le m$.

The loss \eqref{eq:mf_loss} is defined under the supremum norms $\|\cdot\|_{0,\Delta t}$, which are non-smooth and unsuitable for gradient-based optimization. To construct a smooth empirical approximation, for any point $\omega=(\tau,t_k,y,x,a)$ with $t_k\in\mathbb T_K$, $\tau\in\mathcal T\cap[0,t_k]$, $y,x\in\mathbb R^d$, and $a\in\mathbb A$, we consider the empirical residuals
\[\begin{aligned}
 \mathcal R^{P^1}(\theta;\omega) &:= P_\theta^1(\tau,t_k,y,x) - \widehat\Phi^1(\tau,t_k,y,x) \in \mathbb R^d,\\
 \mathcal R_j^{P^2}(\theta;\omega) &:= P_{\theta,j}^2(t_k,x) - \widehat\Phi_j^2(t_k,x) \in \mathbb R^d,\\
 \mathcal R_j^{U^2}(\theta;\omega) &:= U_{\theta,j}^2(t_k,x) - \widehat\Lambda_j(t_k,x) \in \mathbb R,\\
 \mathcal R^{Q^1}(\theta;\omega) &:= Q_\theta^1(\tau,t_k,y,x,a) - \widehat\Psi^1(\tau,t_k,y,x,a) \in \mathbb R,\\
 \mathcal R_j^{Q^2}(\theta;\omega) &:= Q_{\theta,j}^2(t_k,x,a) - \widehat\Psi_j^2(t_k,x,a) \in \mathbb R,
\end{aligned}\]
for $1\le j\le m$, and stack all coordinates into $\mathcal R(\theta;\omega)\in\mathbb R^{d_{\mathcal R}}$ with $d_{\mathcal R}:=(m+1)d+2m+1$. At each training iteration, we draw $M$ sample points $\{\omega_n\}_{n=1}^M$, set $\mathcal R_n(\theta):=\mathcal R(\theta;\omega_n)=\allowbreak(\mathcal R_{1,n}(\theta),\ldots,\mathcal R_{d_{\mathcal R},n}(\theta))^\top$, and define the empirical loss
\begin{equation}\label{eq:mf_emp_loss}
 \widehat{\mathcal L}_{\kappa,\zeta}(\theta)
 :=\sum_{i=1}^{d_{\mathcal R}}\kappa\ln\left(\frac1M\sum_{n=1}^M
             \exp\left(\frac{\sqrt{|\mathcal R_{i,n}(\theta)|^2+\zeta^2}}\kappa\right)\right),
\end{equation}
for $\kappa,\zeta>0$, where $\zeta$ smooths the absolute value and $\kappa$ controls the softmax approximation of the maximum via $\max_{1\le n\le M}z_n-\kappa\ln M\le\kappa\ln(\frac1M\sum_{n=1}^M e^{z_n/\kappa})\le\max_{1\le n\le M}z_n$ ($z_n\in\mathbb R$). The complete backward induction procedure is summarized in Algorithm~\ref{alg:mf_general}.

\begin{algorithm}[t]
\caption{Model-free reinforcement learning algorithm}\label{alg:mf_general}
\begin{algorithmic}[1]
\State \textbf{Input:} Partition $0=T_0<\cdots<T_S=T$ ($T_{i+1}-T_i\le L_0$), local grids $\mathbb T_{K_i}$ ($\Delta t_i=(T_{i+1}-T_i)/K_i$), and global grid $\mathcal T$; data access under Assumption~\ref{assump:mf_data}; network architectures for $(f_\theta^1,f_\theta^2,U_\theta^2,Q_\theta^1,Q_\theta^2)$; batch size $M$, sample sizes $N_X,N_Y,N_W$, quadrature $(a_v,\varpi_v)_{v=1}^{N_A}$, epochs $E$, learning rate schedule $\{\gamma_e\}_{e=1}^E$, and $\kappa,\zeta>0$.
\State \textbf{Output:} Learned tuples $\{\widehat\Theta_i\}_{i=0}^{S-1}$ and assembled policy $\widehat\pi$ on $\mathcal T\setminus\{T\}$.
\State \textbf{Initialize:} $B_{S-1}\gets(F_x,h_x,h)$ at $T$.
\For{$i=S-1,S-2,\ldots,0$}
    \State Initialize $\theta$; suppress index $i$ on $(K,\Delta t,\mathbb T_K,B)$.
    \For{$e=1,\ldots,E$}
        \For{$n=1,\ldots,M$}
            \State Sample $\omega_n=(\tau,t_k,y,x,a)$ with $t_k\in\mathbb T_K$, $\tau\in\mathcal T\cap[0,t_k]$, $y,x\in\mathbb R^d$, and $a\in\mathbb A$.
            \State Query $N_X$ independent samples $X^{(v)}\sim X_{t_k+\Delta t}^{t_k,x,a}$ and reward $r(y,t_k,x,a)$; draw $N_Y$ independent Euler samples $Y^{(v)}$ of $Y_{t_k+\Delta t}^{t_k,x}$.
            \State Compute $\widehat{\mathcal D}P_\theta^1,\widehat{\mathcal D}P_{\theta,j}^2$ via \eqref{eq:mf_empcontrast}; set $\widehat\Psi^1\gets\widehat{\mathcal D}P_\theta^1+\delta(t_k-\tau)r(y,t_k,x,a)$ and $\widehat\Psi_j^2\gets\widehat{\mathcal D}P_{\theta,j}^2$ ($1\le j\le m$).
            \State Simulate $N_W$ independent paths of \eqref{eq:mf_euler} started at $(t_k,x)$, evaluate $S^1_{\Theta_\theta},S^2_{\Theta_\theta}$ via \eqref{eq:mf_quad_prob}--\eqref{eq:mf_quad_S}, and compute $\widehat\Phi^1,\widehat\Phi^2,\widehat\Lambda$ by \eqref{eq:mf_empphi}.
            \State Evaluate $\mathcal R_n(\theta)=\mathcal R(\theta;\omega_n)\in\mathbb R^{d_{\mathcal R}}$.
        \EndFor
        \State Compute $\widehat{\mathcal L}_{\kappa,\zeta}(\theta)$ by \eqref{eq:mf_emp_loss} and update $\theta\gets\theta-\gamma_e\nabla_\theta\widehat{\mathcal L}_{\kappa,\zeta}(\theta)$.
    \EndFor
    \State Set $\widehat\Theta_i\gets\Theta_\theta$ and construct $\widehat\pi_i$ on $\mathbb T_K$ via \eqref{eq:mf_policy} with the normalizing integral approximated by $\mathcal Z_A$ in \eqref{eq:mf_quad_prob}.
    \If{$i>0$}
        \State Transfer $B_{i-1}$ from $\widehat\Theta_i$ via \eqref{eq:mf_transfer}.
    \EndIf
\EndFor
\State Assemble $\widehat\pi(t,x)\gets\widehat\pi_i(t,x)$ for $t\in\mathbb T_{K_i}$, $0\le i<S$.
\State \textbf{Return:} $(\{\widehat\Theta_i\}_{i=0}^{S-1},\widehat\pi)$.
\end{algorithmic}
\end{algorithm}

\subsection{Equilibrium Withdrawals from a Retirement Account}\label{subsec:retirement}

We study a finite-horizon version of the retirement withdrawal model in \cite[Section~5.2]{huang2026policy}. Over a given planning horizon $[0,T]$, a retiree withdraws a proportion $a\in\mathbb A=[0,\bar c]$ of account wealth per unit time, while the account is invested in an asset with expected growth rate $\mu_F$ and volatility $\sigma>0$. Under a relaxed policy $\pi$, the log-wealth satisfies
\[
 dX_s^\pi=\left(\int_{\mathbb A}(c_0-a)\pi(s,X_s^\pi)(a)\,da\right)ds+\sigma\,dW_s,\qquad
 X_t^\pi=x,\qquad c_0=\mu_F-\tfrac12\sigma^2,
\]
and the retiree's objective is
\[
 J^\pi(t,x)=\mathbb E_{t,x}\!\bigg[
 \int_t^T\delta(s-t)\Big(\int_{\mathbb A}U(ae^{X_s^\pi})\pi(s,X_s^\pi)(a)\,da
 +\lambda\mathcal H\bigl(\pi(s,X_s^\pi)\bigr)\Big)\,ds
 +\delta(T-t)\eta_{\rm T}U(e^{X_T^\pi})\bigg],
\]
where $\delta(s)=w_1e^{-\beta_1s}+w_2e^{-\beta_2s}$ is a weighted discount function that induces time inconsistency, $U(c)=-e^{-\varrho c}$ is the exponential utility function, and $\eta_{\rm T}>0$ weights the bequest utility of transferring the remaining account balance $e^{X_T^\pi}$ to beneficiaries at $T$.
The verification of Assumption~\ref{assump:regularity} proceeds analogously to \cite[Section~5.2]{huang2026policy}. Table~\ref{tab:ret-model} lists the model parameters used in our numerical experiment.

\begin{table}[htbp]
\centering
\caption{Model parameters for equilibrium withdrawals.}\label{tab:ret-model}
\small
\begin{tabular}{ll}
\hline
Parameter & Value\\
\hline
Time horizon $T$ & $1$\\
Expected growth rate $\mu_F$ & $0.06$\\
Volatility $\sigma$ & $0.125$\\
Withdrawal upper bound $\bar c$ & $0.25$\\
Terminal weight $\eta_{\rm T}$ & $0.5$\\
Utility parameter $\varrho$ & $1$\\
Entropy parameter $\lambda$ & $1$\\
Discount weights $(w_1,w_2)$ & $(0.5,0.5)$\\
Discount rates $(\beta_1,\beta_2)$ & $(0.1,1)$\\
\hline
\end{tabular}
\end{table}

\paragraph{Model-free algorithm.}
We apply Algorithm~\ref{alg:mf_general} to compute the equilibrium withdrawal policy. Because $G=0$ and $h=0$, the components $V^{*,2}$, $V_x^{*,2}$, and $Q^{2,*}$ vanish identically; we therefore learn only $P_\theta^1=(f_\theta^1)_x$ and $Q_\theta^1$. Moreover, neither the running reward $r(y,t,x,a)=U(ae^x)$ nor the terminal payoff $F(\tau,y,x)=\delta(T-\tau)\eta_{\rm T}U(e^x)$ depends on the reference state $y$ (and $r$ is time-homogeneous), so we suppress $y$ in $F$, $f_\theta^1$, $P_\theta^1$, $Q_\theta^1$, and $S^1_{\Theta_\theta}$. Set $\delta_j(s):=w_je^{-\beta_js}$ for $j=1,2$. Using the discount components $\delta_j$ and the withdrawal amount $ae^x$, we parameterize
\[
\begin{aligned}
 f_\theta^1(\tau,t,x)
 &=F(\tau,x)+\sum_{j=1}^2\delta_j(t-\tau)\phi_{\theta,j}(t,x),\\
 Q_\theta^1(\tau,t,x,a)
 &=\delta(t-\tau)u_\theta(ae^x)
    +\sum_{j=1}^2\delta_j(t-\tau)\psi_{\theta,j}(t,x,a),
\end{aligned}
\]
where $\phi_{\theta,1}$ and $\phi_{\theta,2}$ are neural networks, $u_\theta$ is a parameterized scalar function, and for $j=1,2$, $\psi_{\theta,j}(t,x,\cdot)$ is affine in $a$ with neural-network coefficients depending on $(t,x)$. We train the parameter vector $\theta$ jointly by minimizing \eqref{eq:mf_emp_loss}.
Table~\ref{tab:ret-training} lists the implementation parameters.

\begin{table}[t]
\centering
\caption{Implementation parameters.}\label{tab:ret-training}
\footnotesize
\begin{tabular}{ll}
\hline
Parameter & Value\\
\hline
Time discretization & $S=4$, $K_i=20$, $\Delta t_i=0.0125$\\
Batch size & $M=48$\\
One-step samples per query & $N_X=N_Y=2048$\\
Reference paths per query & $N_W=32$\\
Action quadrature & $N_A=16$ Gauss--Legendre nodes\\
Smoothing parameters & $\kappa=0.004$, $\zeta=10^{-4}$\\
Optimizer & Adam, $E=1600$ epochs/subinterval\\
Learning rate (per subinterval) & Linear decay: $0.004 \to 0.00012$\\
\hline
\end{tabular}
\end{table}

For each sample point $(\tau,t_k,x,a)$ on $[T_i,T_{i+1}]$, we draw $t_k$ uniformly from $\mathbb T_{K_i}$ and $x$ uniformly from $[-3.5,3.5]$. As $Q_\theta^1(t_k,t_k,x,a)$ determines the policy $\pi_{\Theta_\theta}$ in \eqref{eq:mf_policy}, we set $\tau=t_k$ with probability $1/2$ and otherwise sample $\tau$ uniformly from $\mathcal T\cap[0,t_k]$. To evaluate the residuals at the endpoints of $\mathbb A=[0,\bar c]$ as well as in the interior, we sample each endpoint with probability $0.1$ and otherwise draw $a$ uniformly from $\mathbb A$.

Following Algorithm~\ref{alg:mf_general}, we train backward over the $S=4$ subintervals. On the final subinterval $[T_{S-1},T]$, the terminal condition is $g_{S-1}^1=F_x$; on each preceding subinterval $[T_i,T_{i+1}]$ ($i<S-1$), the learned function $\widehat P_{i+1}^1$ from $[T_{i+1},T_{i+2}]$ supplies the terminal condition $g_i^1$ through \eqref{eq:mf_transfer}, and we initialize the parameter vector $\theta$ from that learned on $[T_{i+1},T_{i+2}]$. On each subinterval, when evaluating $\widehat\Phi^1$ in \eqref{eq:mf_empphi} over the $N_W$ reference paths started at $(t_k,x)$, we use a centered estimator for variance reduction, replacing $N_l^{\Delta t,(v)}S^1_{\Theta_\theta}(\tau,t_l,Y_l^{\Delta t,(v)})$ with
\[
 N_l^{\Delta t,(v)}
 \left[S^1_{\Theta_\theta}(\tau,t_l,Y_l^{\Delta t,(v)})
             -S^1_{\Theta_\theta}(\tau,t_l,x)\right].
\]
Since $S^1_{\Theta_\theta}(\tau,t_l,x)$ does not depend on the simulated paths and $\mathbb E[N_l^{\Delta t,(v)}]=0$, this centering leaves $\mathbb E[\widehat\Phi^1(\tau,t_k,x)]$ unchanged.

\begin{figure}[t]
\centering
\includegraphics[width=0.88\textwidth]{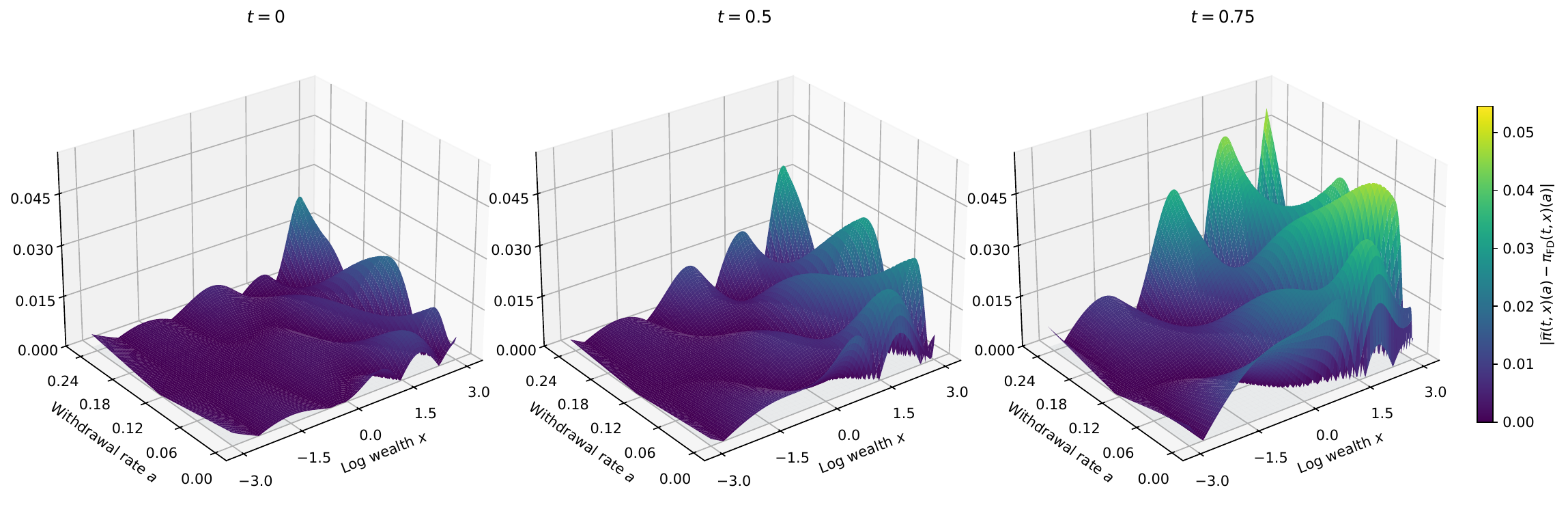}%
\caption{Pointwise policy density differences $|\widehat\pi-\pi_{\rm FD}|$ at $t=0,0.5,0.75$.}\label{fig:ret-errors}
\end{figure}

\paragraph{Finite-difference benchmark.}
To evaluate $\widehat\pi$, we compute a finite-difference reference policy using the two-exponential discount decomposition of \cite[Section~5]{huang2026policy}.
Specifically, setting $V^{*,1}(\tau,t,x)=\sum_{j=1}^2\delta_j(t-\tau)v_j^*(t,x)$ reduces \eqref{eq:EEHJB} to the coupled parabolic PDE system
\begin{align*}
 &(v_j^*)_t+\tfrac12\sigma^2(v_j^*)_{xx}-\beta_jv_j^*
 +\int_{\mathbb A}\bigl[(c_0-a)(v_j^*)_x+U(ae^x)\bigr]\pi^*(t,x)(a)\,da
 +\lambda\mathcal H\bigl(\pi^*(t,x)\bigr)=0,\\
 &v_j^*(T,x)=\eta_{\rm T}U(e^x),
\end{align*}
for $j=1,2$, where $\pi^*$ is given by \eqref{eq:gibbs_policy} with $Z^*(t,x)=\sum_{j=1}^2 w_j(v_j^*)_x(t,x)$. We solve this system by finite differences on $[-6,6]$ and substitute the resulting approximation of $Z^*$ into \eqref{eq:gibbs_policy} to obtain the benchmark policy $\pi_{\rm FD}$.

\paragraph{Numerical results.}
We compare $\widehat\pi$ computed by Algorithm~\ref{alg:mf_general} with $\pi_{\rm FD}$ on a uniform test grid $\mathcal G$ over $(\mathcal T\setminus\{T\})\times[-3,3]\times[0,\bar c]$. Our numerical experiment shows that the maximum absolute policy density difference between $\widehat\pi$ and $\pi_{\rm FD}$ is
\[
 E_\infty^{\rm test}:=\max_{(t_k,x,a)\in\mathcal G}
 \big|\widehat\pi(t_k,x)(a)-\pi_{\rm FD}(t_k,x)(a)\big| = 0.05454,
\]
which is small relative to the density scale $1/\bar c=4$ on $\mathbb A=[0,\bar c]$ (the value of the uniform density on $\mathbb A$). This close agreement between $\widehat\pi$ and $\pi_{\rm FD}$ is further illustrated in Figure~\ref{fig:ret-errors}, which displays the pointwise differences $|\widehat\pi-\pi_{\rm FD}|$ on $[-3,3]\times[0,\bar c]$ at $t=0,0.5,0.75$.

\appendix
\section*{Proofs of Auxiliary Lemmas}

\begin{proof}[Proof of Lemma~\ref{lem:mf_regular}]
By \cite[Theorem~4.1]{huang2026policy}, the solution $(V^{*,1},V^{*,2})\in\Theta_{[0,T]}^{(2)}\times C^2([0,T]\times\mathbb R^d)$ satisfies $[V^{*,1}]^{(2)}_{[0,T]}+\|V^{*,2}\|^{(2)}\le C$, which together with the boundedness of $b,r,\delta$ and \eqref{eq:mf_exactQ} implies $\|\Theta^*\|^{(0)}\le C$. By Assumption~\ref{assump:regularity}(iii) and \eqref{eq:mf_policy}, this also gives $\sup_{(t,x,a)}|q_{\Theta^*}(t,x,a)|\le C$, so $\pi^*$ is uniformly bounded above and away from zero and $|\mathcal H(\pi^*(t,x))|\le C$.

Let $(V^{n,1},V^{n,2})$ denote the iterates generated by the model-based PIA in \cite{huang2026policy}. By \cite[Proposition~3.2(ii)]{huang2026policy}, $|V_x^{n,1}(\tau,t,y,x)-V_x^{n,1}(\tau,t,y',x)|\le [V_{xy}^{n,1}]^{(0)}_{[0,T]}|y-y'|\le C|y-y'|$. Since $V_x^{n,1}\to V_x^{*,1}$ uniformly on $\Delta[0,T]\times\mathbb R^d\times\mathbb R^d$ as $n\to\infty$ by \cite[Theorem~4.1]{huang2026policy}, this bound is preserved in the limit. Combining it with $[V^{*,1}]^{(2)}_{[0,T]}+\|V^{*,2}\|^{(2)}\le C$ yields, for all $x,x',y,y'\in\mathbb R^d$, $(\tau,t)\in\Delta[0,T]$, and $1\le j\le m$,
\begin{equation}\label{eq:mf_spatial_lip}
\begin{aligned}
 |V_x^{*,1}(\tau,t,y,x)-V_x^{*,1}(\tau,t,y',x')|&\le C(|x-x'|+|y-y'|),\\
 |V_{j,x}^{*,2}(t,x)-V_{j,x}^{*,2}(t,x')|+|V_j^{*,2}(t,x)-V_j^{*,2}(t,x')|&\le C|x-x'|.
\end{aligned}
\end{equation}

For any $f\in C^2([s_1,s_2]\times\mathbb R^d)$, $1\le i\le d$, and $\eta>0$, set $g_\eta(t,x):=\eta^{-1}(f(t,x+\eta e_i)-f(t,x))$, where $e_i$ is the $i$-th coordinate unit vector. By Taylor's theorem and the mean value theorem, $|g_\eta(t,x)-f_{x_i}(t,x)|\le\frac12\eta\|f_{xx}\|^{(0)}$ and $|g_\eta(t,x)-g_\eta(s,x)|\le 2\eta^{-1}\|f_t\|^{(0)}|t-s|$ for all $t,s\in[s_1,s_2]$. Hence,
\begin{equation}\label{eq:mf_diff_quotient}
\begin{aligned}
 |f_{x_i}(t,x)-f_{x_i}(s,x)|
 &\le |f_{x_i}(t,x)-g_\eta(t,x)|+|g_\eta(s,x)-f_{x_i}(s,x)|+|g_\eta(t,x)-g_\eta(s,x)|\\
 &\le \eta\|f_{xx}\|^{(0)}+2\eta^{-1}\|f_t\|^{(0)}|t-s|.
\end{aligned}
\end{equation}
Applying \eqref{eq:mf_diff_quotient} with $\eta=\sqrt{|t-s|}$ ($t\ne s$) to $f=V^{*,1}(\tau,\cdot,y,\cdot)$ on $[\tau,T]\times\mathbb R^d$ and $f=V_j^{*,2}$ on $[0,T]\times\mathbb R^d$, and summing over $i=1,\dots,d$, gives $|f_x(t,x)-f_x(s,x)|\le C\sqrt{|t-s|}$. Combining this with \eqref{eq:mf_spatial_lip} and $\|V_{j,t}^{*,2}\|^{(0)}\le C$ yields \eqref{eq:mf_reg_V2x}, \eqref{eq:mf_reg_V2}, and
\begin{equation}\label{eq:mf_reg_V1_t}
 |V_x^{*,1}(\tau,t,y,x)-V_x^{*,1}(\tau,s,y,x)|\le C\sqrt{|t-s|}.
\end{equation}

For fixed $\tau,\tau'\in[0,T]$ and $y\in\mathbb R^d$, set $D(s,x):=V_x^{*,1}(\tau,s,y,x)-V_x^{*,1}(\tau',s,y,x)$ on $[\tau\vee\tau',T]\times\mathbb R^d$. From \eqref{eq:mf_exactQ}, \eqref{eq:mf_S}, and the uniform boundedness of $b,r,\delta'$, and $\mathcal H(\pi^*)$, $|S^1_{\Theta^*}(\tau,s,y,x)-S^1_{\Theta^*}(\tau',s,y,x)|\le C(|D(s,x)|+|\tau-\tau'|)$. For any $[t_1,t_2]\subseteq[\tau\vee\tau',T]$ and $s\in[t_1,t_2)$, subtracting \eqref{eq:mf_cont_rep} at $\tau$ and $\tau'$ and applying Cauchy--Schwarz and \eqref{estimate_1} gives
\begin{align*}
 |D(s,x)|
 &\le \mathbb E|\nabla\mathcal X_{t_2}^{s,x}|\,\|D(t_2,\cdot)\|^{(0)}
 +C\int_s^{t_2}\mathbb E|N_u^{s,x}|\big(\|D\|_{[t_1,t_2]\times\mathbb R^d}^{(0)}+|\tau-\tau'|\big)\,du\\
 &\le C\|D(t_2,\cdot)\|^{(0)}
 +C\sqrt{t_2-t_1}\big(\|D\|_{[t_1,t_2]\times\mathbb R^d}^{(0)}+|\tau-\tau'|\big).
\end{align*}
Taking the supremum over $[t_1,t_2]\times\mathbb R^d$, choosing $L_\tau\in(0,1]$ with $C\sqrt{L_\tau}\le 1/2$, and absorbing $\frac12\|D\|_{[t_1,t_2]\times\mathbb R^d}^{(0)}$ onto the left-hand side yields $\|D\|_{[t_1,t_2]\times\mathbb R^d}^{(0)}\le C\|D(t_2,\cdot)\|^{(0)}+C|\tau-\tau'|$ whenever $t_2-t_1\le L_\tau$. At $t=T$, Assumption~\ref{assump:regularity}(iv) gives $|D(T,x)|=|F_x(\tau,y,x)-F_x(\tau',y,x)|\le C|\tau-\tau'|$. Backward induction from $T$ down to $\tau\vee\tau'$ then yields $\|D\|_{[\tau\vee\tau',T]\times\mathbb R^d}^{(0)}\le C|\tau-\tau'|$. For $(\tau,t),(\tau',s)\in\Delta[0,T]$ with $t\le s$ without loss of generality, combining \eqref{eq:mf_spatial_lip}, \eqref{eq:mf_reg_V1_t}, and the bound on $D$ establishes \eqref{eq:mf_reg_V1}.

Combining \eqref{eq:mf_exactQ} with \eqref{eq:mf_reg_V1}, \eqref{eq:mf_reg_V2x}, $\|\Theta^*\|^{(0)}\le C$, and Assumption~\ref{assump:regularity}(i),(v) directly shows that $Q_j^{2,*}$ satisfies \eqref{eq:mf_reg_V2x} and $Q^{1,*}$ satisfies \eqref{eq:mf_reg_V1} uniformly in $a\in\mathbb A$. In particular, evaluating \eqref{eq:mf_reg_V1} for $Q^{1,*}$ at $(\tau,y)=(t,x)$ and $(\tau',y')=(s,x')$ gives $|Q^{1,*}(t,t,x,x,a)-Q^{1,*}(s,s,x',x',a)|\le C(|x-x'|+\sqrt{|t-s|})$. By Assumption~\ref{assump:regularity}(iii), $\|V^{*,2}\|^{(0)}\le C$, and \eqref{eq:mf_reg_V2}, each map $(t,x)\mapsto G_{z_j}(t,x,V^{*,2}(t,x))$ is bounded and Lipschitz continuous. Combining these bounds with \eqref{eq:mf_reg_V2x} for $Q_j^{2,*}$ in \eqref{eq:mf_policy} yields $\sup_{a\in\mathbb A}|q_{\Theta^*}(t,x,a)-q_{\Theta^*}(s,x',a)|\le C(|x-x'|+\sqrt{|t-s|})$. Since $\sup_{(t,x,a)}|q_{\Theta^*}(t,x,a)|\le C$, applying the mean value theorem argument in Steps~1--2 of Lemma~\ref{lem:mf_stability} to \eqref{eq:mf_policy} with $(q_{\Theta^*}(t,x,\cdot),q_{\Theta^*}(s,x',\cdot))$ in place of $(q_\Theta(t_k,x,\cdot),q_{\Theta'}(t_k,x,\cdot))$ and integrating over $\mathbb A$ yields
\[
 \|\pi^*(t,x)-\pi^*(s,x')\|_{L^1(\mathbb A)} + |\mathcal H(\pi^*(t,x))-\mathcal H(\pi^*(s,x'))|
 \le C\big(|x-x'|+\sqrt{|t-s|}\big).
\]
Finally, by \eqref{eq:mf_S} and $\int_{\mathbb A}\pi^*(t,x)(a)\,da=1$,
\begin{align*}
 &|S^1_{\Theta^*}(\tau,t,y,x)-S^1_{\Theta^*}(\tau',s,y',x')|\\
 &\quad \le \sup_{a\in\mathbb A}|Q^{1,*}(\tau,t,y,x,a)-Q^{1,*}(\tau',s,y',x',a)|
 +[Q^{1,*}]_{[0,T]}^{(0)}\|\pi^*(t,x)-\pi^*(s,x')\|_{L^1(\mathbb A)}\\
 &\qquad +\lambda|\delta(t-\tau)-\delta(s-\tau')|\,|\mathcal H(\pi^*(t,x))|
 +\lambda\|\delta\|^{(0)}|\mathcal H(\pi^*(t,x))-\mathcal H(\pi^*(s,x'))|.
\end{align*}
Combining this with the established bound for $Q^{1,*}$, the preceding estimate, $\|\Theta^*\|^{(0)}\le C$, $|\mathcal H(\pi^*)|\le C$, and $\delta\in C^2([0,T])$, we deduce \eqref{eq:mf_reg_V1} for $S^1_{\Theta^*}$. The bound \eqref{eq:mf_reg_V2x} for $S^2_{\Theta^*,j}$ follows by similar arguments.
\end{proof}

\begin{proof}[Proof of Lemma~\ref{lem:mf_contrast}]
Fix $\Delta t\in(0,T]$ and $(t,x,a)\in[0,T-\Delta t]\times\mathbb R^d\times\mathbb A$. On a probability space carrying a standard $d$-dimensional Brownian motion $W$, we couple $X^{t,x,a}$ with $Y_{t+\Delta t}^{t,x}=x+\sigma(t,x)(W_{t+\Delta t}-W_t)$, which preserves the law of $Y_{t+\Delta t}^{t,x}$ and leaves \eqref{eq:mf_contrast} unchanged. For brevity, we suppress the superscripts $(t,x,a)$ and $(t,x)$ below. Under Assumption~\ref{assump:regularity}, $\mathbb E|X_s-x|^2\le C(s-t)$ for $s\in[t,t+\Delta t]$ and $\mathbb E|Y_{t+\Delta t}-x|^2=\Delta t\,|\sigma(t,x)|^2\le C\Delta t$. Subtracting $Y_{t+\Delta t}$ from $X_{t+\Delta t}$ gives
\[
 X_{t+\Delta t}-Y_{t+\Delta t}
 =\int_t^{t+\Delta t}b(s,X_s,a)\,ds
 +\int_t^{t+\Delta t}[\sigma(s,X_s)-\sigma(t,x)]\,dW_s.
\]
By the boundedness of $b$, Lipschitz continuity of $\sigma$, and It\^o isometry,
\[
 \mathbb E|X_{t+\Delta t}-Y_{t+\Delta t}|^2
 \le C(\Delta t)^2+C\int_t^{t+\Delta t}\big((s-t)^2+\mathbb E|X_s-x|^2\big)\,ds
 \le C(\Delta t)^2.
\]
By \eqref{eq:mf_contrast}, $(f-f')_x=p-p'$, and Cauchy--Schwarz,
\[
 |\mathcal D_{\Delta t,t,a}p(x)-\mathcal D_{\Delta t,t,a}p'(x)|
 \le (\Delta t)^{-1}\|p-p'\|^{(0)}\mathbb E|X_{t+\Delta t}-Y_{t+\Delta t}|
 \le C\|p-p'\|^{(0)},
\]
establishing the first assertion.

Next, assume $p$ is Lipschitz continuous. From \eqref{eq:mf_contrast},
\begin{align*}
 |\mathcal D_{\Delta t,t,a}p(x)-b(t,x,a)\cdot p(x)|
 &\le |p(x)|\,\big|(\Delta t)^{-1}\mathbb E[X_{t+\Delta t}-Y_{t+\Delta t}]-b(t,x,a)\big|\\
 &\quad +(\Delta t)^{-1}\mathbb E\big|f(X_{t+\Delta t})-f(Y_{t+\Delta t})-p(x)\cdot(X_{t+\Delta t}-Y_{t+\Delta t})\big|.
\end{align*}
Since the stochastic integral in $X_{t+\Delta t}-Y_{t+\Delta t}$ has zero mean, the Lipschitz continuity of $b$ yields
\[
 \big|(\Delta t)^{-1}\mathbb E[X_{t+\Delta t}-Y_{t+\Delta t}]-b(t,x,a)\big|
 \le C(\Delta t)^{-1}\int_t^{t+\Delta t}\big(s-t+\mathbb E|X_s-x|\big)\,ds\le C\sqrt{\Delta t}.
\]
For the second term, since $f_x=p$,
\begin{align*}
 &\big|f(X_{t+\Delta t})-f(Y_{t+\Delta t})-p(x)\cdot(X_{t+\Delta t}-Y_{t+\Delta t})\big|\\
 &\quad \le\int_0^1\big|p(Y_{t+\Delta t}+v(X_{t+\Delta t}-Y_{t+\Delta t}))-p(x)\big|\,|X_{t+\Delta t}-Y_{t+\Delta t}|\,dv\\
 &\quad \le\operatorname{Lip}(p)\big(|Y_{t+\Delta t}-x|\,|X_{t+\Delta t}-Y_{t+\Delta t}|+\tfrac12|X_{t+\Delta t}-Y_{t+\Delta t}|^2\big).
\end{align*}
Taking expectations, applying Cauchy--Schwarz with the moment estimates above, and dividing by $\Delta t$ bounds the second term by $C\operatorname{Lip}(p)\sqrt{\Delta t}$. Combining the two estimates yields the second assertion.
\end{proof}

\begin{proof}[Proof of Lemma~\ref{lem:mf_euler}]
Fix $k\in\{0,\dots,K\}$ and $x\in\mathbb R^d$. For brevity, we suppress the superscript $(t_k,x)$ from $(\mathcal X^{t_k,x},\nabla\mathcal X^{t_k,x},N^{t_k,x})$ and $(Y^{\Delta t,t_k,x},\mathcal J^{\Delta t,t_k,x},N^{\Delta t,t_k,x})$ throughout the proof. For $l\in\{k,\dots,K-1\}$ and $s\in[t_l,t_{l+1}]$, define
\begin{equation}\label{eq:mf_interpolants}
\begin{aligned}
 \bar Y_s &:= Y_l^{\Delta t} + \sigma(t_l,Y_l^{\Delta t})(W_s-W_{t_l}),\\
 \bar{\mathcal J}_s &:= \mathcal J_l^{\Delta t} + \sum_{v=1}^d \sigma_x^v(t_l,Y_l^{\Delta t})\mathcal J_l^{\Delta t}(W_s^v-W_{t_l}^v),
\end{aligned}
\end{equation}
so $\bar Y_{t_l}=Y_l^{\Delta t}$ and $\bar{\mathcal J}_{t_l}=\mathcal J_l^{\Delta t}$ for all $l\in\{k,\dots,K\}$. Applying \eqref{eq:mf_diff_quotient} to each entry $\sigma_{ij}$ with $\eta=\sqrt{|s-u|}$ ($s\ne u$) together with Assumption~\ref{assump:regularity} yields, for each $v\in\{1,\dots,d\}$,
\begin{equation}\label{eq:mf_Dx_sigma_modulus}
\begin{aligned}
 |\sigma_x^v(s,z)|&\le C,\\
 |\sigma_x^v(s,z)-\sigma_x^v(u,z')|&\le C\big(|z-z'|+\sqrt{|s-u|}\big).
\end{aligned}
\end{equation}

\textbf{Step 1.} We first prove the estimates for $(\mathcal X,Y^{\Delta t})$. For each $p\ge 2$, $l\in\{k,\dots,K-1\}$, and $s\in[t_l,t_{l+1}]$,
\begin{equation}\label{eq:mf_local_increments}
 \mathbb E|\mathcal X_s-\mathcal X_{t_l}|^p + \mathbb E|\bar Y_s-Y_l^{\Delta t}|^p
 \le C_p(s-t_l)^{p/2} \le C_p(\Delta t)^{p/2}.
\end{equation}
For $t'\in[t_k,b_0]$, applying the Burkholder--Davis--Gundy inequality, H\"older's inequality, the Lipschitz continuity of $\sigma$, and \eqref{eq:mf_local_increments} gives
\begin{align*}
 \mathbb E\sup_{t_k\le s\le t'}|\mathcal X_s-\bar Y_s|^p
 &= \mathbb E\sup_{t_k\le s\le t'}\Bigg|\sum_{l=k}^{K-1}\int_{t_l\wedge s}^{t_{l+1}\wedge s}\big(\sigma(u,\mathcal X_u)-\sigma(t_l,Y_l^{\Delta t})\big)\,dW_u\Bigg|^p\\
 &\le C_p\sum_{l=k}^{K-1}\int_{t_l\wedge t'}^{t_{l+1}\wedge t'}\mathbb E|\sigma(u,\mathcal X_u)-\sigma(t_l,Y_l^{\Delta t})|^p\,du\\
 &\le C_p\sum_{l=k}^{K-1}\int_{t_l\wedge t'}^{t_{l+1}\wedge t'}\Big(\mathbb E\sup_{t_k\le w\le u}|\mathcal X_w-\bar Y_w|^p
 +\mathbb E|\bar Y_u-Y_l^{\Delta t}|^p+|u-t_l|^p\Big)\,du\\
 &\le C_p\int_{t_k}^{t'}\mathbb E\sup_{t_k\le w\le u}|\mathcal X_w-\bar Y_w|^p\,du + C_p(\Delta t)^{p/2}.
\end{align*}
Gronwall's inequality then yields
\begin{equation}\label{eq:mf_X_diff_sup}
 \mathbb E\sup_{t_k\le s\le b_0}|\mathcal X_s-\bar Y_s|^p \le C_p(\Delta t)^{p/2}.
\end{equation}
Combining \eqref{eq:mf_X_diff_sup} with $\bar Y_{t_l}=Y_l^{\Delta t}$ and \eqref{eq:mf_local_increments} gives
\begin{equation}\label{eq:mf_X_step_diff}
\begin{aligned}
 \mathbb E\max_{k\le l\le K}|\mathcal X_{t_l}-Y_l^{\Delta t}|^p &\le C_p(\Delta t)^{p/2},\\
 \max_{k\le l<K}\sup_{s\in[t_l,t_{l+1}]}\mathbb E|\mathcal X_s-Y_l^{\Delta t}|^p &\le C_p(\Delta t)^{p/2}.
\end{aligned}
\end{equation}

\textbf{Step 2.} Building on Step~1, we next prove the estimates for $(\nabla\mathcal X,\mathcal J^{\Delta t})$. Since $|\sigma_x^v|\le C$, the Burkholder--Davis--Gundy and Gronwall inequalities applied to the linear equations for $\nabla\mathcal X$ and $\bar{\mathcal J}$ yield $\mathbb E\sup_{t_k\le s\le b_0}(|\nabla\mathcal X_s|^p+|\bar{\mathcal J}_s|^p)\le C_p$ for every $p\ge 2$. In particular,
\begin{equation}\label{eq:mf_J_discrete_moments}
 \mathbb E\max_{k\le l\le K}|\mathcal J_l^{\Delta t}|^p \le C_p,
\end{equation}
which combined with \eqref{eq:mf_interpolants} and $|\sigma_x^v|\le C$ gives, for $s\in[t_l,t_{l+1}]$,
\begin{equation}\label{eq:mf_J_local_increments}
 \mathbb E|\bar{\mathcal J}_s-\mathcal J_l^{\Delta t}|^p \le C_p(s-t_l)^{p/2} \le C_p(\Delta t)^{p/2}.
\end{equation}
For $t'\in[t_k,b_0]$, applying the Burkholder--Davis--Gundy inequality, H\"older's inequality, and $|\sigma_x^v|\le C$ yields
\begin{align*}
 \mathbb E\sup_{t_k\le s\le t'}|\nabla\mathcal X_s-\bar{\mathcal J}_s|^p
 &\le C_p\sum_{l=k}^{K-1}\sum_{v=1}^d\int_{t_l\wedge t'}^{t_{l+1}\wedge t'}\Big(\mathbb E\sup_{t_k\le w\le u}|\nabla\mathcal X_w-\bar{\mathcal J}_w|^p
 +\mathbb E|\bar{\mathcal J}_u-\mathcal J_l^{\Delta t}|^p\\
 &\qquad\qquad +\mathbb E\big|\big[\sigma_x^v(u,\mathcal X_u)-\sigma_x^v(t_l,Y_l^{\Delta t})\big]\mathcal J_l^{\Delta t}\big|^p\Big)\,du\\
 &\le C_p\int_{t_k}^{t'}\mathbb E\sup_{t_k\le w\le u}|\nabla\mathcal X_w-\bar{\mathcal J}_w|^p\,du + C_p(\Delta t)^{p/2},
\end{align*}
where the last inequality uses \eqref{eq:mf_J_local_increments} together with Cauchy--Schwarz, \eqref{eq:mf_Dx_sigma_modulus}, \eqref{eq:mf_X_step_diff}, and \eqref{eq:mf_J_discrete_moments}:
\[
 \mathbb E\big|\big[\sigma_x^v(u,\mathcal X_u)-\sigma_x^v(t_l,Y_l^{\Delta t})\big]\mathcal J_l^{\Delta t}\big|^p
 \le C_p\big(\mathbb E|\mathcal X_u-Y_l^{\Delta t}|^{2p}+(\Delta t)^p\big)^{1/2}\big(\mathbb E|\mathcal J_l^{\Delta t}|^{2p}\big)^{1/2}
 \le C_p(\Delta t)^{p/2}.
\]
Gronwall's inequality then gives
\begin{equation}\label{eq:mf_gradX_diff_sup}
 \mathbb E\sup_{t_k\le s\le b_0}|\nabla\mathcal X_s-\bar{\mathcal J}_s|^p \le C_p(\Delta t)^{p/2},
\end{equation}
and hence
\begin{equation}\label{eq:mf_gradX_step_diff}
 \mathbb E\max_{k\le l\le K}|\nabla\mathcal X_{t_l}-\mathcal J_l^{\Delta t}|^p \le C_p(\Delta t)^{p/2}.
\end{equation}
Setting $p=2$ in \eqref{eq:mf_X_step_diff}, \eqref{eq:mf_J_discrete_moments}, and \eqref{eq:mf_gradX_step_diff} establishes the first two bounds of the lemma.

\textbf{Step 3.} Finally, using Steps~1 and~2, we establish the estimates for $N^{\Delta t}$. For $k<l\le K$,
\[
 (t_l-t_k)(N_{t_l}-N_l^{\Delta t})
 =\sum_{u=k}^{l-1}\int_{t_u}^{t_{u+1}}\big(\sigma^{-1}(s,\mathcal X_s)\nabla\mathcal X_s
 -\sigma^{-1}(t_u,Y_u^{\Delta t})\mathcal J_u^{\Delta t}\big)^\top dW_s.
\]
From $\|\sigma^{-1}\|^{(0)}\le C$ and $A^{-1}-B^{-1}=-A^{-1}(A-B)B^{-1}$, it follows that $\sigma^{-1}$ is Lipschitz in $(t,x)$. For $s\in[t_u,t_{u+1}]$, Cauchy--Schwarz with $p=4$ in \eqref{eq:mf_X_step_diff} and \eqref{eq:mf_J_discrete_moments} yields $\mathbb E|[\sigma^{-1}(s,\mathcal X_s)-\sigma^{-1}(t_u,Y_u^{\Delta t})]\mathcal J_u^{\Delta t}|^2\le C(\mathbb E|\mathcal X_s-Y_u^{\Delta t}|^4+(\Delta t)^4)^{1/2}(\mathbb E|\mathcal J_u^{\Delta t}|^4)^{1/2}\le C\Delta t$. Combining this with $\|\sigma^{-1}\|^{(0)}\le C$, \eqref{eq:mf_J_local_increments}, and \eqref{eq:mf_gradX_diff_sup} (for $p=2$) gives
\[
 \mathbb E\big|\sigma^{-1}(s,\mathcal X_s)\nabla\mathcal X_s-\sigma^{-1}(t_u,Y_u^{\Delta t})\mathcal J_u^{\Delta t}\big|^2\le C\Delta t.
\]
Applying the It\^o isometry yields $\mathbb E|(t_l-t_k)(N_{t_l}-N_l^{\Delta t})|^2\le C(t_l-t_k)\Delta t$, and likewise, by \eqref{eq:mf_J_discrete_moments} with $p=2$, $\mathbb E|(t_l-t_k)N_l^{\Delta t}|^2\le\sum_{u=k}^{l-1}\Delta t\,(\|\sigma^{-1}\|^{(0)})^2\mathbb E|\mathcal J_u^{\Delta t}|^2\le C(t_l-t_k)$. Dividing by $(t_l-t_k)^2$ gives $\mathbb E|N_l^{\Delta t}|^2\le C/(t_l-t_k)$, completing the proof.
\end{proof}

\bibliography{ref}
\end{document}